\documentclass[12pt]{amsart}
\usepackage{amssymb}
\usepackage{enumitem}
\usepackage{graphicx}
\usepackage[T1]{fontenc}
\newtheorem{theorem}{Theorem}[section]
\newtheorem{corollary}[theorem]{Corollary}
\newtheorem{lemma}[theorem]{Lemma}
\newtheorem{proposition}[theorem]{Proposition}

\theoremstyle{definition}
\newtheorem{definition}[theorem]{Definition}
\newtheorem{remark}[theorem]{Remark}
\newtheorem{example}[theorem]{Example}

\usepackage{color}

\makeatletter
\@namedef{subjclassname@2010}{%
	\textup{2010} Mathematics Subject Classification}
\makeatother

\begin{document}
	
	\baselineskip=19pt

\title{On categorical isomorphisms  and rigidity for continuous groupoid actions}

\author[R. Liu]{Rui Liu}
\address{School of Mathematical Science, Yangzhou University\\
 Yangzhou 225002, China}
\email{liurui20240048@163.com}

\author[X. Q. Qiang]{Xiangqi Qiang}
\address{School of Science, Jiangsu University of Science and Technology\\ Zhenjiang 212100, China}
\email{xq.qiang@just.edu.cn}

\author[C. J. Hou]{Chengjun Hou}
\address{School of Mathematical Science, Yangzhou University\\
 Yangzhou 225002, China}
\email{cjhou@yzu.edu.cn}

\thanks{Corresponding author: Chengjun Hou}	
\thanks{Research  supported by the National Natural Science Foundation of China (Grant
	No. 12271469,  12401156)}

\begin{abstract}
We investigate continuous actions of \'etale groupoids and develop a categorical framework for groupoid actions. Within this framework, two groupoid actions are isomorphic if and only if the associated transformation groupoids are isomorphic, if and only if there exists an essential stabiliser-preserving continuous orbit equivalence between them. This provides a categorical reformulation of continuous orbit equivalence for groupoid actions without assuming topological freeness. We further show that, if two groupoid actions are isomorphic in the categorical sense via an orbit morphism whose cocycle is continuously cohomologous to a groupoid isomorphism, then they are conjugate. As applications, we establish isomorphism rigidity results,  which assert that, under the assumptions of torsion freeness for each isotropy group $\mathcal{G}_u^u$ and the ubiquitously fiberwise amenability
 for $\mathcal{H}$, if $\mathcal{G}\curvearrowright X$ is a groupoid action with continuous $\mathcal{H}$-cocycle rigidity, then the categorical isomorphism between two actions $\mathcal{G}\curvearrowright X$ and $\mathcal{H}\curvearrowright Y$ implies their conjugacy. This generalizes the continuous orbit equivalence rigidity for group actions.
\end{abstract}


\maketitle
\section{Introduction}
The classification problem up to orbit equivalence of topological dynamical systems constitutes an important research branch. An early celebrated result in this direction is the work on strong orbit equivalence of minimal homeomorphisms on Cantor sets given by  Giordano, Putnam and Skau (\cite{Giordano1995}). Later, Boyle and Tomiyama generalized this result to the case of topologically free homeomorphisms on compact Hausdorff spaces (\cite{Tomiyama1996}).   Li initiated a systematic study in \cite{LXG,LXP} of continuous orbit equivalence for topological free actions  and partial actions of general groups, using the associated transformation groupoids, reduced groupoid $C^*$-algebras and their canonical Cartan subalgebras.   Analogous results hold for Ore semigroup actions on compact spaces by surjective local homeomorphisms and injective map actions (\cite{QM,QD}). We note that these results depend on topological freeness of actions. Though seemingly natural, these conditions are by no means generic. In \cite{TM}, the authors removed the assumption of topological freeness for group actions and studied the more general notion of (essential) stabiliser-preserving orbit equivalence. Under the hypothesis that the essential stabilisers are torsion-free and abelian, the existence of essential stabiliser-preserving continuous orbit equivalence between two group actions is equivalent to the existence of an isomorphism between transformation groupoids, and also equivalent to the existence of  a diagonal-preserving isomorphism between the associated crossed products. In \cite{GC}, the authors gave a categorical characterization of continuous orbit equivalence for partial dynamical systems by introducing the concept of orbit morphisms between partial dynamical systems, and  showed that two partial dynamical systems are isomorphic in the categorical sense if and only if there exists an essential stabiliser-preserving continuous orbit equivalence between them. This categorical interpretation extends the classification beyond the topologically free case and makes explicit the groupoid theoretic mechanism underlying the $C^*$-algebraic analysis of partial dynamical systems.

Groupoid actions are a broader class of  topological dynamical systems that includes group actions, and their some dynamical properties can be characterized in terms of the associated transformation groupoids (\cite{FMM,FMT}). Recently, the second author of this paper studied the continuous orbit equivalence for actions of  \'{e}tale groupoids on compact Hausdorff spaces, and related it to isomorphism of transformation groupoids and Cartan-preserving isomorphisms of reduced groupoid $C^*$-algebras under the assumption of topological freeness for groupoid actions (\cite{Q}).

Inspired by the preceding works, we develop a categorical framework to characterize continuous orbit equivalence for groupoid actions. Specifically, we first introduce the notion of orbit morphisms between two groupoid actions and construct a category $\mathrm{GS}$ whose objects are continuous actions of \'{e}tale groupoids and whose morphisms are orbit morphisms. We then establish a fully faithful functor from this category to the category of \'etale groupoids with groupoid homomorphisms as morphisms. As a consequence, two groupoid actions are isomorphic in the categorical sense if and only if their associated transformation groupoids are isomorphic. These are equivalent to the existence of an essential stabiliser-preserving continuous orbit equivalence. In particular, if the groupoid actions are assumed to be topologically free, these results are consistent with Qiang's results in \cite{Q}. We also provide a counterexample showing that continuous orbit equivalence does not imply categorical isomorphism.

Regarding the continuous orbit equivalence rigidity for discrete group actions, Li established in \cite{LXG} that for two topologically free and continuously orbit equivalent actions $G\curvearrowright X$ and $H \curvearrowright Y$ on compact spaces, if $G$ is torsion-free and amenable, and $G\curvearrowright X$ is continuous $H$-cocycle rigid, then $G\curvearrowright X$ and $H \curvearrowright Y$ are conjugate. In \cite{J}, Jiang  proved that  that any two continuous minimal (topologically free) actions of the infinite
dihedral group on an infinite compact Hausdorff space are continuously orbit equivalent only if they are conjugate. Qiang proved that continuous orbit equivalence rigidity holds for a special class of topologically free groupoid actions for which every fiber of the moment maps is connected (\cite{Q}). The conjugacy between groupoid actions is a stronger notion than categorical isomorphism and continuous orbit equivalence. On the corresponding rigidity problem, we assert that if two groupoid actions are categorical isomorphic via an orbit isomorphism $(\varphi,a)$ such that the cocycle $a$ is continuously cohomologous to a groupoid isomorphism, then they are conjugate. For the actions of \'{e}tale group bundles, under the assumptions of amenability and torsion-freeness for the fiber groups, continuous cocycle rigidity together with categorical isomorphism can imply conjugacy, which is a direct generalization of \cite[Theorem 1.7]{LXG}. As for general \'{e}tale groupoid actions on compact spaces, we draw on the notion of ubiquitous fiberwise amenability introduced by Ma and Wu (\cite{MW}). For two \'{e}tale groupoids $\mathcal{G}$ and $\mathcal{H}$ satisfying that each isotropy fiber of $\mathcal{G}$ is torsion-free and $\mathcal{H}$ is ubiquitously fiberwise amenable, we show that, if $\mathcal{G}\curvearrowright X$ and $\mathcal{H}\curvearrowright Y$ are two categorical isomorphic actions  via an orbit morphism $(\varphi,a)$ such that the cocycle $a$ is continuously cohomologous to a strong groupoid homomorphism, then they are conjugate. In particular, under the assumptions for $\mathcal{G}$, $\mathcal{H}$ and on the continuous $\mathcal{H}$-cocycle rigidity, the topological freeness and the continuous orbit equivalence can imply conjugacy for \'{e}tale groupoid actions.

The paper is organized as follows. In Section 2, we provide some necessary background on groupoids and groupoid actions, and present several examples of groupoid actions. Section 3 characterises isomorphisms and continuous orbit equivalence of groupoid actions from a categorical perspective. In Section 4, we study the categorical isomorphic rigidity for \'{e}tale groupoid actions.

\section{Preliminaries}	
  Given a groupoid $\mathcal{G}$, we denote by $\mathcal{G}^{(0)}$ its unit  space and $\mathcal{G}^{(2)}$ the set of composable pairs. The range   and source maps $r, s: \mathcal{G}\rightarrow \mathcal{G}^{(0)}$ are defined by $r(\gamma)=\gamma\gamma^{-1}$ and $s(\gamma)=\gamma^{-1}\gamma$, respectively. Throughout this paper, we only  deal with locally compact Hausdorff \'{e}tale groupoids, meaning that the range map $r$ and the source map $s$ are local homeomorphisms.
  For $u,v\in \mathcal{G}^{(0)}$, we write $\mathcal{G}^u=r^{-1}(u)$, $\mathcal{G}_v=s^{-1}(v)$ and $\mathcal{G}^u_v=r^{-1}(u)\cap s^{-1}(v)$. The isotropy subgroupoid of a groupoid $\mathcal{G}$ is $\mathrm{Iso}(\mathcal{G})=\cup_{u\in \mathcal{G}^{(0)}}\mathcal{G}^u_u$. Given a groupoid $\mathcal{G}$, a subset $B$ of $\mathcal{G}$ is said to be a bisection if  the restrictions of $r$ and $s$ to $B$ are both injective. The family of all open bisections forms a basis for the topology on $\mathcal{G}$. A subgroupoid $\mathcal{L}$ of $\mathcal{G}$ is called wide if $\mathcal{L}^{(0)}=\mathcal{G}^{(0)}$.

A continuous map $\pi: \mathcal{G}\rightarrow \mathcal{H}$ between \'{e}tale groupoids is called a homomorphism if, for every composable pair $(\gamma,\sigma)\in \mathcal{G}^{(2)}$, the pair $(\pi(\gamma),\pi(\sigma))$ belongs to $\mathcal{H}^{(2)}$ and $\pi(\gamma\sigma)=\pi(\gamma)\pi(\sigma)$. Moreover, if $\pi$ is also a homeomorphism, it is called an isomorphism.

\begin{definition}
Let $\mathcal{G}$ be an \'etale groupoid and $X$ be a locally compact Hausdorff space. A continuous (left) action of $\mathcal{G}$ on $X$ is defined by a continuous surjection $\rho_X: X\rightarrow \mathcal{G}^{(0)}$ and a continuous  map $(\gamma,x)\mapsto \gamma\cdot x$ from $\mathcal{G}\ast X:=\{(\gamma,x)\in \mathcal{G}\times X: s(\gamma)=\rho_X(x)\}$ to $X$ such that
\begin{enumerate}
\item[(i)] $\rho_X(x)\cdot x=x$ for all $x\in X$;
\item[(ii)] If $(\sigma,\gamma)\in \mathcal{G}^{(2)}$ and $(\gamma,x)\in \mathcal{G}\ast X$, then $(\sigma, \gamma\cdot x)\in \mathcal{G}\ast X$ and $\sigma\cdot (\gamma\cdot x)=(\sigma\gamma)\cdot x$.\end{enumerate}
We call the map $\rho_X$ the anchor map, and denote  such a groupoid action by $\mathcal{G}\curvearrowright X$.
\end{definition}

\begin{remark}
Associated to an action $\mathcal{G}\curvearrowright X$, the transformation groupoid, denoted by $\mathcal{G}\ltimes X$, is the set $\mathcal{G}\ast X$ with multiplication
$$(\gamma,x)(\sigma,y)=(\gamma\sigma,y) \ \mbox{only if} \ x=\sigma\cdot y \ \mbox{and} \ (\gamma,\sigma)\in \mathcal{G}^{(2)},$$
and inverse $$(\gamma,x)^{-1}=(\gamma^{-1},\gamma\cdot x).$$
Endowed with the relative product topology,
$\mathcal{G}\ltimes X$ is an \'{e}tale groupoid with the range map $r(\gamma,x)=(r(\gamma),\gamma\cdot x)$ and the source map $s(\gamma,x)=(s(\gamma),x)$ for all $(\gamma,x)\in\mathcal{G}\ltimes X$ (\cite{DP}). Note that $\rho_X(\gamma\cdot x)=r(\gamma)$ for all $(\gamma,x)\in \mathcal{G}\ast X$. By the identification $(\rho_X(x),x)$ with $x$ for each $x\in X$, we can identify the
unit space $\mathcal{G}\ltimes X^{(0)}=\{(\rho_X(x),x):x\in X\}$ with $X$.

For  $A\subseteq \mathcal{G}$ and $F\subseteq X$, let $A\ast F=(A\times F)\cap (\mathcal{G}\ltimes X)$. Given an open bisection $U\subseteq \mathcal{G}$, for each $x$ in the open subset $\rho_X^{-1}(s(U))$ of $X$, there exists a unique element, denoted by $\xi_U(x)$, in $U$ such that $\rho_X(x)=s(\xi_U(x))$. Then we have a continuous map $\xi_U$ from $\rho_X^{-1}(s(U))$ onto $U$. For each open subset $V\subseteq \rho_X^{-1}(s(U))$, the set $U\ast V=\{(\xi_U(x),x): x\in V\}$ is an open bisection of $\mathcal{G}\ltimes X$. Moreover, the family of all subsets, $U\ast V$, where $U\subseteq\mathcal{G}$ is an open bisection and $V\subseteq \rho_X^{-1}(s(U))$ is open, is a basis for the topology on $\mathcal{G}\ltimes X$.
\end{remark}

\begin{example}\label{ex1}
The following are examples of groupoid actions.
\begin{enumerate}
\item[(1)] Each action $\Gamma \curvearrowright X$ of a countable discrete group $\Gamma$ on a locally compact Hausdorff space $X$ is a groupoid action. The anchor map is the constant map and $\gamma\cdot x=\gamma x$ for $\gamma\in\Gamma, x\in X$.
\item[(2)] Each \'{e}tale groupoid $\mathcal{G}$ acts continuously on its unit space $\mathcal{G}^{(0)}$. In this case, the anchor map is the identity map on $\mathcal{G}^{(0)}$, and the action of $\mathcal{G}$ on $\mathcal{G}^{(0)}$ is defined by $\gamma\cdot s(\gamma)=r(\gamma)$ for $\gamma\in \mathcal{G}$. The corresponding transformation groupoid is $\mathcal{G}\ltimes \mathcal{G}^{(0)}=\{(\gamma, s(\gamma)):\gamma\in \mathcal{G}\}$, which is isomorphic to $\mathcal{G}$ under the map, $(\gamma,s(\gamma))\in \mathcal{G}\ltimes \mathcal{G}^{(0)}\mapsto \gamma\in \mathcal{G}$.
\item[(3)] Each \'{e}tale groupoid $\mathcal{G}$ acts on itself by left multiplication, with the range map as the anchor map. The associated
transformation groupoid is the composable-pairs space $\mathcal{G}^{(2)}$.
\item[(4)] Let $\mathcal{G}\curvearrowright X$ and $\mathcal{H}\curvearrowright Y$ be two groupoid actions with anchor maps $\rho_X$ and $\rho_Y$, respectively. Let $\mathcal{G}\times \mathcal{H}$ be the direct product of $\mathcal{G}$ and $\mathcal{H}$. Then $\mathcal{G}\times \mathcal{H}$ is an \'{e}tale groupoid in a canonical way.
Define $\rho:(x,y)\in X\times Y\mapsto (\rho_X(x),\rho_Y(y))\in (\mathcal{G}\times \mathcal{H})^{(0)}$ and let
$$(\mathcal{G}\times \mathcal{H})\ast (X\times Y)=\{((\gamma,\sigma),(x,y)):s(\gamma)=\rho_X(x),s(\sigma)=\rho_Y(y)\}.$$
Then the operation, $(\gamma,\sigma)\cdot(x,y)=(\gamma\cdot x,\sigma\cdot y)$ for $((\gamma,\sigma),(x,y))\in(\mathcal{G}\times \mathcal{H})\ast (X\times Y)$, defines a groupoid action $(\mathcal{G}\times\mathcal{H})\curvearrowright (X\times Y)$.
\end{enumerate}
\end{example}

Let $c: \mathcal{G}\ltimes X\rightarrow \mathcal{G}$ be defined by $c(\gamma,x)=\gamma$ for $(\gamma,x)\in \mathcal{G}\ltimes X$. Then $c$ is a continuous groupoid homomorphism from $\mathcal{G}\ltimes X$ onto $\mathcal{G}$. We write $C_r^*(\mathcal{G}\ltimes X)$ for the reduced groupoid $C^*$-algebra of $\mathcal{G}\ltimes X$, into which $C_0(X)$ is naturally embedded as a  $C^*$-subalgebra. We refer the readers to \cite{Renault1980, AS, DP} for more details on groupoids, groupoid actions and the associated groupoid $C^*$-algebras.

\section{The category of groupoid actions}

We begin by introducing the category $\mathrm{GS}$, whose objects are continuous groupoid actions and whose morphisms are orbit morphisms with a natural composition law, and then prove that $\mathrm{GS}$ embeds fully faithfully into $\mathrm{ETG}$, the category of \'etale groupoids, together with continuous groupoid homomorphisms. We first introduce the notion of an orbit morphism.

\begin{definition}\label{def31}
Let $\mathcal{G}\curvearrowright X$ and $\mathcal{H}\curvearrowright Y$ be two groupoid actions. For continuous maps $\varphi:X\rightarrow Y$ and $a:\mathcal{G}\ast X \rightarrow \mathcal{H}$, we say the pair $(\varphi,a)$ an orbit morphism from $\mathcal{G}\curvearrowright X$ to $\mathcal{H}\curvearrowright Y$, if the following properties hold:
\begin{enumerate}
\item[(i)]  $a(\gamma,x)\in \mathcal{H}_{\rho_Y(\varphi(x))}$ and $\varphi(\gamma\cdot x)=a(\gamma,x)\cdot \varphi(x)$, for all $(\gamma,x)\in \mathcal{G}\ast X$;
\item[(ii)] $a(\gamma\eta,x)=a(\gamma,\eta\cdot x)a(\eta,x)$ for all $(\gamma,\eta)\in \mathcal{G}^{(2)}$, $(\eta,x)\in \mathcal{G}\ast X$.\end{enumerate}

Let  $\mathrm{Hom}(\mathcal{G}\curvearrowright X,\mathcal{H}\curvearrowright Y)$ be the set of all orbit morphisms from $\mathcal{G}\curvearrowright X$ to $\mathcal{H}\curvearrowright Y$. Briefly, we write  $\mathrm{Hom}(\mathcal{G}\curvearrowright X)=\mathrm{Hom}(\mathcal{G}\curvearrowright X,\mathcal{G}\curvearrowright X)$.
\end{definition}

\begin{remark}\label{re31}
In Definition \ref{def31}, if $(\gamma,\eta)\in \mathcal{G}^{(2)}$ and $(\eta,x)\in \mathcal{G}\ast X$, then $(\gamma,\eta\cdot x) \in \mathcal{G}\ast X$. By (i), we have $a(\gamma,\eta\cdot x)\in \mathcal{H}_{\rho_Y(\varphi(\eta\cdot x))}$ and $\rho_Y(\varphi(\eta\cdot x))=r(a(\eta,x))$. Therefore, $s(a(\gamma,\eta\cdot x))=\rho_Y(\varphi(\eta\cdot x))=r(a(\eta,x))$. Thus the right hand of the equation in (ii) is well-defined. It follows that the map, $a_x: \gamma\in \mathcal{G}_{\rho_X(x)}\mapsto a(\gamma,x)\in \mathcal{H}_{\rho_Y(\varphi(x))}$ is well-defined for each $(\varphi,a)\in \mathrm{Hom}(\mathcal{G}\curvearrowright X,\mathcal{H}\curvearrowright Y)$ and $x\in X$.
\end{remark}

\begin{lemma}\label{le31} For $(\varphi,a)\in \mathrm{Hom}(\mathcal{G}\curvearrowright X,\mathcal{H}\curvearrowright Y)$ and $(\psi,b)\in \mathrm{Hom}(\mathcal{H}\curvearrowright Y,\mathcal{K}\curvearrowright Z)$, let $b\circ a$ be the continuous map from $\mathcal{G}\ast X$ to $\mathcal{K}$ sending $(\gamma,x)$ to $b(a(\gamma,x),\varphi(x))$. Then $(\psi\circ \varphi,b\circ a)\in \mathrm{Hom}(\mathcal{G}\curvearrowright X,\mathcal{K}\curvearrowright Z)$. We say  $(\psi\circ \varphi,b\circ a)$ the composition of $(\psi,b)$ and $(\varphi,a)$, denoted by $(\psi,b)(\varphi,a)=(\psi\circ \varphi,b\circ a)$.
\end{lemma}

\begin{proof}
For $(\gamma,x)\in \mathcal{G}\ast X$, we have $(a(\gamma,x),\varphi(x))\in \mathcal{H}\ast Y$, hence $b(a(\gamma,x),\varphi(x))\in \mathcal{K}_{\rho_Z(\psi(\varphi(x)))}$. Thus $b\circ a$ is well-defined. By the continuity of $a$ and $b$, the map $b\circ a$ is continuous. Moreover, for all $(\gamma,x)\in \mathcal{G}\ast X$,
$$\psi\circ\varphi(\gamma\cdot x)=\psi(a(\gamma,x)\cdot \varphi(x))=b(a(\gamma,x),\varphi(x))\cdot\psi(\varphi(x)).$$

Given any $(\gamma,\eta)\in \mathcal{G}^{(2)}$, $(\eta,x)\in \mathcal{G}\ast X$, we have $(a(\gamma,\eta\cdot x),a(\eta,x))\in \mathcal{H}^{(2)}$, $(a(\eta,x),\varphi(x))\in \mathcal{H}\ast Y$ and
\begin{align*}
b\circ a(\gamma\eta,x)=&\ b(a(\gamma\eta,x),\varphi(x))=b(a(\gamma,\eta\cdot x)a(\eta,x),\varphi(x))\\
=& \ b(a(\gamma,\eta\cdot x),a(\eta,x)\cdot\varphi(x))b(a(\eta,x),\varphi(x))\\
=& \ b(a(\gamma,\eta\cdot x),\varphi(\eta\cdot x))b(a(\eta,x),\varphi(x))=b\circ a(\gamma,\eta\cdot x) b\circ a(\eta,x).
\end{align*}
Hence, $(\psi\circ \varphi,b\circ a)\in \mathrm{Hom}(\mathcal{G}\curvearrowright X,\mathcal{K}\curvearrowright Z)$.
\end{proof}

\begin{remark}\label{re32} For a groupoid action $\mathcal{G}\curvearrowright X$, the pair $(id_X,c)\in \mathrm{Hom}(\mathcal{G}\curvearrowright X)$, where $id_X$ is the identity map on $X$ and $c$ is the canonical projection from $\mathcal{G}\ast X$ onto $\mathcal{G}$.
We denote by $id_{\mathcal{G}\curvearrowright X}$ the orbit morphism $(id_X,c)$ and call it the identity orbit morphism on $\mathcal{G}\curvearrowright X$. Clearly, $(\varphi,a)\,\, id_{\mathcal{G}\curvearrowright X}=(\varphi,a)$, $id_{\mathcal{H}\curvearrowright Y}\,\, (\varphi,a)=(\varphi,a)$ for all $(\varphi,a)\in \mathrm{Hom}(\mathcal{G}\curvearrowright X,\mathcal{H}\curvearrowright Y)$.
\end{remark}

Since the composition of orbit morphisms is trivially associative, Lemma \ref{le31} and Remark \ref{re32} imply the following result.

\begin{proposition}\label{pro31}
The collection of all \'{e}tale groupoid actions and orbit morphisms constitutes a category, denoted by $\mathrm{GS}$.
\end{proposition}

It is well known that \'{e}tale groupoids with continuous groupoid homomorphisms as morphisms form a category, denoted by $\mathrm{ETG}$. For two \'{e}tale groupoids $\mathcal{K}$ and $\mathcal{L}$, denote by $\mbox{Hom}(\mathcal{K},\mathcal{L})$ the set of all continuous groupoid homomorphisms from $\mathcal{K}$ into $\mathcal{L}$.

\begin{lemma}\label{le32}
Let $(\varphi,a)\in \mathrm{Hom}(\mathcal{G}\curvearrowright X,\mathcal{H}\curvearrowright Y)$. Define $\Lambda_{(\varphi,a)}:\mathcal{G}\ltimes X \rightarrow \mathcal{H}\ltimes Y$ by $\Lambda_{(\varphi,a)}(\gamma,x)=(a(\gamma,x),\varphi(x))$. Then $\Lambda_{(\varphi,a)}$ is a continuous groupoid homomorphism.
\end{lemma}
\begin{proof}
By the definition of orbit morphisms, $\Lambda_{(\varphi,a)}$ is well-defined and continuous. Suppose that $((\gamma_1,x_1),(\gamma_2,x_2))\in (\mathcal{G}\ltimes X)^{(2)}$, then $x_1=\gamma_2\cdot x_2$, $(\gamma_1,\gamma_2)\in \mathcal{G}^{(2)}$ and $(\gamma_1,\gamma_2\cdot x_2)(\gamma_2,x_2)=(\gamma_1\gamma_2,x_2)$. Moreover, $\varphi(x_1)=\varphi(\gamma_2\cdot x_2)=a(\gamma_2,x_2)\cdot\varphi(x_2)$ and $s(a(\gamma_1,x_1))=\rho_Y(\varphi(x_1))=r(a(\gamma_2,x_2))$. Hence, $(a(\gamma_1,x_1),a(\gamma_2,x_2))\in \mathcal{H}^{(2)}$, $((a(\gamma_1,x_1),\varphi(x_1)),(a(\gamma_2,x_2),\varphi(x_2)))\in (\mathcal{H}\ltimes Y)^{(2)}$ and
\begin{align*}
\Lambda_{(\varphi,a)}(\gamma_1,x_1)\Lambda_{(\varphi,a)}(\gamma_2,x_2)=& \ (a(\gamma_1,x_1),\varphi(x_1))(a(\gamma_2,x_2),\varphi(x_2))=(a(\gamma_1,x_1)a(\gamma_2,x_2),\varphi(x_2))\\
=&\ (a(\gamma_1\gamma_2,x_2),\varphi(x_2))=\Lambda_{(\varphi,a)}(\gamma_1\gamma_2,x_2).
\end{align*}
Therefore, $\Lambda_{(\varphi,a)}$ is a continuous groupoid homomorphism.
\end{proof}

\begin{theorem}\label{th31}
There exists a fully faithful functor $F:\mathrm{GS}\rightarrow \mathrm{ETG}$, which maps a groupoid action $\mathcal{G}\curvearrowright X$ to its transformation groupoid $\mathcal{G}\ltimes X$, and sends an orbit morphism $(\varphi,a)\in \mathrm{Hom}(\mathcal{G}\curvearrowright X,\mathcal{H}\curvearrowright Y)$ to the continuous groupoid homomorphism $\Lambda_{(\varphi,a)}: \mathcal{G}\ltimes X \rightarrow \mathcal{H}\ltimes Y$.
\end{theorem}

\begin{proof}
For the identity orbit morphism $(id_X,c)\in \mathrm{Hom}(\mathcal{G}\curvearrowright X)$, we have
 $\Lambda_{(id_X,c)}=id_{\mathcal{G}\ltimes X}$. Given $(\varphi,a)\in \mathrm{Hom}(\mathcal{G}\curvearrowright X,\mathcal{H}\curvearrowright Y)$ and $(\psi,b)\in \mathrm{Hom}(\mathcal{H}\curvearrowright Y,\mathcal{K}\curvearrowright Z)$, for each $(\gamma,x)\in \mathcal{G}\ltimes X$, we have $$\Lambda_{(\psi,b)(\varphi,a)}(\gamma,x)=(b(a(\gamma,x),\varphi(x),\psi(\varphi(x))))
=\Lambda_{(\psi,b)}(a(\gamma,x),\varphi(x))=\Lambda_{(\psi,b)}\Lambda_{(\varphi,a)}(\gamma,x).$$
This means that $\Lambda_{(\psi,b)(\varphi,a)}=\Lambda_{(\psi,b)}\Lambda_{(\varphi,a)}$.
The preservation of associativity follows from a similar argument. Therefore, $F$ is a functor.

For two actions $\mathcal{G}\curvearrowright X$ and $\mathcal{H}\curvearrowright Y$, we next show that the map:  $(\varphi,a)\rightarrow \Lambda_{(\varphi,a)}$ is a bijection from $\mathrm{Hom}(\mathcal{G}\curvearrowright X,\mathcal{H}\curvearrowright Y)$ onto $\mathrm{Hom}(\mathcal{G}\ltimes X,\mathcal{H}\ltimes Y)$.

  Assume that $\Lambda_{(\varphi,a)}=\Lambda_{(\psi,b)}$ for $(\varphi,a),(\psi,b)\in \mathrm{Hom}(\mathcal{G}\curvearrowright X,\mathcal{H}\curvearrowright Y)$. Then $(a(\gamma,x),\varphi(x))=(b(\gamma,x),\psi(x))$, thus  $a(\gamma,x)=b(\gamma,x)$ and $\varphi(x)=\psi(x)$ for all $(\gamma,x)\in \mathcal{G}\ltimes X$. Hence $a=b$. In particular, for any $x\in X$, since $(\rho_X(x),x)\in \mathcal{G}\ltimes X$, we have $\varphi(x)=\psi(x)$. Thus $\varphi=\psi$.

For surjectivity, take $\theta\in \mbox{Hom}(\mathcal{G}\ltimes X, \mathcal{H}\ltimes Y)$.
Let $\varphi$ be the restriction of $\theta$ to the unit space $X$, and define $a(\gamma,x)=c\theta(\gamma,x)$, where $c$ is the canonical map from $\mathcal{H}\ltimes Y$ onto $\mathcal{H}$. Then $\varphi: X\rightarrow Y$ is continuous, $a:\mathcal{G}\ast X\rightarrow \mathcal{H}$ satisfies the  continuous cocycle condition in (ii) of Definition \ref{def31}, and
  $\theta(\gamma, x)=(a(\gamma,x),\varphi(x))$ for all $(\gamma,x)\in \mathcal{G}\ltimes X$.
  Moreover, for any $(\gamma,x)\in \mathcal{G}\ltimes X$, we have
$$s(a(\gamma,x))=a(s(\gamma,x))=a(\rho_X(x),x)=c\theta(\rho_X(x),x)=c(\rho_Y(\varphi(x)),\varphi(x))=\rho_Y(\varphi(x))$$
and
$$\varphi(\gamma\cdot x)=\theta(\gamma, x)=\theta(r(\gamma,x))=r(\theta(\gamma,x))=r(a(\gamma,x),\varphi(x))=a(\gamma,x)\cdot\varphi(x).$$
Therefore, $(\varphi,a)$ is an orbit morphism and $\theta(\gamma,x)=\Lambda_{(\varphi,a)}(\gamma,x)$.
\end{proof}

Next, we establish a connection between isomorphism of two groupoid actions in the category and their continuous orbit equivalence.

\begin{definition}\label{def32}
We say an orbit morphism $(\varphi,a)\in \mathrm{Hom}(\mathcal{G}\curvearrowright X,\mathcal{H}\curvearrowright Y)$  is an isomorphism in the category $\mathrm{GS}$, if there exists an orbit morphism $(\psi,b)\in \mathrm{Hom}(\mathcal{H}\curvearrowright Y,\mathcal{G}\curvearrowright X)$ such that $(\varphi,a)(\psi,b)=id_{\mathcal{H}\curvearrowright Y}$ and $(\psi,b)(\varphi,a)=id_{\mathcal{G}\curvearrowright X}$. In this case, $(\psi,b)$ is called the inverse of $(\varphi,a)$.

Moreover, two  actions $\mathcal{G}\curvearrowright X$ and $\mathcal{H}\curvearrowright Y$ are said to be isomorphic in the category $\mathrm{GS}$, if there exists an isomorphism $(\varphi,a)\in \mathrm{Hom}(\mathcal{G}\curvearrowright X,\mathcal{H}\curvearrowright Y)$.

\end{definition}

\begin{remark}\label{re33}
If $(\psi,b)\in \mathrm{Hom}(\mathcal{H}\curvearrowright Y,\mathcal{G}\curvearrowright X)$ is the inverse of $(\varphi,a)$ in $\mathrm{GS}$, then $\varphi$ is a homeomorphism with inverse $\psi$, and
$$a(b(\alpha,y),\varphi^{-1}(y))=\alpha,\,\,\,\,\,\,\,b(a(\gamma,x),\varphi(x))=\gamma$$ for $(\alpha,y)\in \mathcal{H}\ast Y$ and $(\gamma,x)\in \mathcal{G}\ast X$.
\end{remark}

\begin{lemma}\label{le33} Let $(\varphi,a)\in Hom(\mathcal{G}\curvearrowright X,\mathcal{H}\curvearrowright Y)$. If $\varphi$ is a homeomorphism from $X$ onto $Y$, and for each $x\in X$, the map $a_x:\gamma\in\mathcal{G}_{\rho_X(x)}\rightarrow a(\gamma,x)\in\mathcal{H}_{\rho_Y(\varphi(x))}$ is a bijection, then $a^{-1}(U)$ is an open bisection of $\mathcal{G}\ltimes X$ for each open bisection $U\subseteq \mathcal{H}$.
\end{lemma}
\begin{proof} We first show that the map $a$ is surjective. In fact, for $\sigma\in \mathcal{H}$, since the anchor map $\rho_Y$ and the map $\varphi$ are surjective, we can choose $x\in X$ and $y\in Y$ such that $\rho_Y(y)=s(\sigma)$ and $\varphi(x)=y$. Hence $\sigma\in H_{\rho_Y(\varphi(x))}$. Since $a_x$ is bijective, there is $\gamma\in \mathcal{G}_{\rho_X(x)}$ such that $a(\gamma,x)=\sigma$.

Let $U$ be a nonempty open bisection of $\mathcal{H}$. From the continuity and surjectivity of $a$, the set $a^{-1}(U)$ is nonempty and open. It remains to show that $a^{-1}(U)$ is a bisection of $\mathcal{G}\ltimes X$. Let $(\gamma_1,x_1),(\gamma_2,x_2)\in a^{-1}(U)$.

If $s(\gamma_1,x_1)=s(\gamma_2,x_2)$, then $x_1=x_2$, thus $s(a(\gamma_1,x_1))=\rho_Y(\varphi(x_1))=s(a(\gamma_2,x_2))$. Since $U$ is a bisection, $a_{x_1}(\gamma_1)=a_{x_1}(\gamma_2)$. As $a_{x_1}$ is injective and $\gamma_1,\gamma_2\in \mathcal{G}_{\rho_X(x_1)}$, it follows that $\gamma_1=\gamma_2$. Hence the source map $s$ is injective on $a^{-1}(U)$.

If $r(\gamma_1,x_1)=r(\gamma_2,x_2)$, then $\gamma_1\cdot x_1=\gamma_2\cdot x_2$, thus $a(\gamma_1,x_1)\varphi(x_1)=\varphi(\gamma_1\cdot x_1)=\varphi(\gamma_2\cdot x_2)=a(\gamma_1,x_1)\varphi(x_2)$. It follows that
$r(a(\gamma_1,x_1))=r(a(\gamma_2,x_2))$. Since $U$ is a bijection,  $a(\gamma_1,x_1)=a(\gamma_2,x_2)$,  which gives that $\varphi(x_1)=\varphi(x_2)$, thus $x_1=x_2$. Also since $a_{x_1}(\gamma_1)=a_{x_1}(\gamma_2)$, we have $\gamma_1=\gamma_2$ . Hence, the range map $r$ is also injective on $a^{-1}(U)$.
\end{proof}

\begin{proposition}\label{pro32} Let $(\varphi,a)\in \mathrm{Hom}(\mathcal{G}\curvearrowright X,\mathcal{H}\curvearrowright Y)$. Then $(\varphi,a)$ is an isomorphism in $\mathrm{GS}$ if and only if $\varphi$ is a homeomorphism, and for each $x\in X$, the map $a_x:\mathcal{G}_{\rho_X(x)}\rightarrow \mathcal{H}_{\rho_Y(\varphi(x))}$ is a bijection.
\end{proposition}

\begin{proof}
Assume that $(\varphi,a)$ is isomorphic in $\mathrm{GS}$, and let $(\psi,b)$ be its inverse. By Remark \ref{re33}, it suffices to claim that $a_x$ is bijective.

For $\alpha\in \mathcal{H}_{\rho_Y(\varphi(x))}$, we have $(\alpha,\varphi(x))\in\mathcal{H}\ast Y$. Combining Remark \ref{re33} with the observation that $b(\alpha,\varphi(x))\in \mathcal{G}_{\rho_X(x)}$, we obtain $\alpha=a(b(\alpha,\varphi(x)),x)=a_x(b(\alpha,\varphi(x)))$. Thus, $a_x$ is surjective. For $\gamma,\sigma\in \mathcal{G}_{\rho_X(x)}$, if $a_x(\gamma)=a_x(\sigma)$, then $\gamma=b(a(\gamma,x),\varphi(x))=b(a(\sigma,x),\varphi(x))=\sigma$, thus $a_x$ is injective.

Conversely, let $(\varphi, a)$ be an orbit morphism such that $\varphi$ is a homeomorphism and $a_x:\mathcal{G}_{\rho_X(x)}\rightarrow \mathcal{H}_{\rho_Y(\varphi(x))}$ is a bijection for each $x\in X$. Let $\psi$ be the inverse of $\varphi$. For each $(\sigma,y)\in H\ast Y$, we have $\sigma\in \mathcal{H}_{\rho_Y(\varphi(x))}$, where $x=\psi(y)$.  Hence there exists a unique element, denoted by $b(\sigma,y)$, in $\mathcal{G}_{\rho_X(x)}$ such that $a(b(\sigma,y),x)=\sigma$. This establishes a map $b$ from $\mathcal{H}\ast Y$ into $\mathcal{G}$, sending $(\sigma,y)$ to $b(\sigma,y)$. We next show that $(\psi,b)$ is the inverse of $(\varphi,a)$ in $\mathrm{GS}$.

Suppose that  $(\sigma_i,y_i)\rightarrow(\sigma,y)$ in $\mathcal{H}\ast Y$. Take an open bisection $U$ of $\mathcal{H}$ containing $\sigma$ and set $V=\rho_Y^{-1}(s(U))$. Then $U\ast V$ is an open bisection neighbourhood of $(\sigma,y)$.  Without loss of generality, assume that $(\sigma_i,y_i)\in U\ast V$ for all $i$. By the definition of $b$, $a(b(\sigma_i,y_i), \psi(y_i))=\sigma_i$ and $a(b(\sigma,y),\psi(y))=\sigma$, which are all in $U$. That is, $(b(\sigma_i,y_i), \psi(y_i)), (b(\sigma,y),\psi(y))\in a^{-1}(U)$ for each $i$.
Note that $s(b(\sigma_i,y_i), \psi(y_i))=\psi(y_i)\rightarrow \psi(y)=s(b(\sigma,y),\psi(y))$. It follows from that the source map $s$ is a homeomorphism from $a^{-1}(U)$ onto $s(a^{-1}(U))$. Thus $(b(\sigma_i,y_i), \psi(y_i))\rightarrow (b(\sigma,y),\psi(y))$, which implies that $b(\sigma_i,y_i)\rightarrow b(\sigma,y)$. Hence $b$ is continuous.

For $(\alpha,y)\in \mathcal{H}\ast Y$, we have $b(\alpha,y)\in \mathcal{G}_{\rho_X(\psi(y))}$. Since $(\varphi,a)$ is an orbit morphism, $\varphi(b(\alpha,y)\cdot \psi(y))=a(b(\alpha,y), \psi(y))\cdot y=\alpha\cdot y$. Therefore, $\psi(\alpha\cdot y)=b(\alpha,y)\cdot \psi(y)$, i.e., the condition (i) in Definition \ref{def31} holds.

For $(\alpha,\beta) \in \mathcal{H}^{(2)}$ and $(\beta,y)\in \mathcal{H}\ast Y$. Set $\gamma=b(\alpha\beta,y)$, $\gamma_1=b(\alpha,\beta\cdot y)$ and $\gamma_2=b(\beta,y)$. By the preceding paragraph and the definition of $b$, we have
$$a(\gamma,\psi(y))=\alpha\beta=a(\gamma_1,\psi(\beta\cdot y))a(\gamma_2,\psi(y))=a(\gamma_1\gamma_2,\psi(y)).$$
Since $a_{\psi(y)}$ is a bijection, $\gamma=\gamma_1\gamma_2$, which implies that $b$ is a cocycle. Hence $(\psi,b)\in \mathrm{Hom}(\mathcal{H}\curvearrowright Y,\mathcal{G}\curvearrowright X)$.

From the definition of $b$, it follows immediately that $(\varphi,a)(\psi,b)=id_{\mathcal{H}\curvearrowright Y}$ and $(\psi,b)(\varphi,a)=id_{\mathcal{G}\curvearrowright X}$. Consequently, $(\varphi,a)$ is an isomorphism in GS.
\end{proof}

Like group actions, given a groupoid action $\mathcal{G}\curvearrowright X$, for $x\in X$, we write
$$\operatorname{Stab}(x):=\{\gamma\in \mathcal{G}_{\rho_X(x)}:\gamma\cdot x=x\}$$
 for the stabiliser of $x$ in $\mathcal{G}$. We also write
 $$\operatorname{Stab}^{\mathrm{ess}}(x):=\left\{\gamma\in \mathcal{G}_{\rho_X(x)}: \begin{array}{l}\mbox{ $\exists$ open bisection $U$ and open subset $V\subseteq \rho_X^{-1}(s(U))$ such} \\ \mbox{ that $\gamma\in U$, $x\in V$, and $\sigma\in \operatorname{Stab}(y)$ for all $(\sigma,y)\in U\ast V$}\end{array} \right\},$$
for the essential stabiliser of $x$ in $\mathcal{G}$. It is straight forward to verify that $\operatorname{Stab}(x)$ is a subgroup of $\mathcal{G}_{\rho_X(x)}^{\rho_X(x)}$, and $\operatorname{Stab}^{\mathrm{ess}}(x)\subseteq \operatorname{Stab}(x)$ for each $x\in X$.

\begin{lemma} \label{34}For $x\in X$, $\operatorname{Stab}^{\mathrm{ess}}(x)$ is a subgroup of $\mathcal{G}_{\rho_X(x)}^{\rho_X(x)}$.
\end{lemma}

\begin{proof} For $\gamma\in \mathcal{G}$, it follows from the definition that $\gamma\in \operatorname{Stab}^{\mathrm{ess}}(x)$ if and only if there exist an open bisection neighbourhood $U$ of $\gamma$ and an open subset $V\subseteq  \rho_X^{-1}(s(U))$ containing $x$ such that  $U\ast V\subseteq \operatorname{Iso}(\mathcal{G}\ltimes X)$.

Since $(\rho_X(x),x)\in \mathcal{G}^{(0)}\ast X\subseteq \operatorname{Iso}(\mathcal{G}\ltimes X)$, we have $\rho_X(x)\in \operatorname{Stab}^{\mathrm{ess}}(x)$. Next take $\gamma_1,\gamma_2\in \operatorname{Stab}^{\mathrm{ess}}(x)$. Then $\gamma_1\gamma_2\in \mathcal{G}_{\rho_X(x)}^{\rho_X(x)}$. From the above paragraph, there exist open bisections $U_{\gamma_1}$ and $U_{\gamma_2}$ containing $\gamma_1$ and $\gamma_2$, respectively,  and  an open set $V\subseteq (\rho_X^{-1}(s(U_{\gamma_1}))\cap \rho_X^{-1}(s(U_{\gamma_2})))$ containing $x$, such that $U_{\gamma_1}\ast V, U_{\gamma_2}\ast V \subseteq \operatorname{Iso}(\mathcal{G}\ltimes X)$. Let $W=V\cap \rho_X^{-1}(s(U_{\gamma_1}U_{\gamma_2}))$. Then $U_{\gamma_1}U_{\gamma_2}$ is an open bisection neighbourhood of $\gamma_1\gamma_2$ and $U_{\gamma_1}U_{\gamma_2}\ast W\subseteq \operatorname{Iso}(\mathcal{G}\ltimes X)$. Hence  $\gamma_1\gamma_2\in \operatorname{Stab}^{\mathrm{ess}}(x)$. Finally, let $\gamma\in\operatorname{Stab}^{\mathrm{ess}}(x)$. Then there exist an open bisection neighbourhood $U_\gamma$ of $\gamma$ and an open subset $V\subseteq\rho_X^{-1}(s(U_\gamma))$ containing $x$ such that $(\gamma,x)\in U_\gamma\ast V \subseteq \operatorname{Iso}(\mathcal{G}\ltimes X)$. Therefore $(\gamma^{-1},x)\in U_\gamma^{-1}\ast V \subseteq \operatorname{Iso}(\mathcal{G}\ltimes X)$ and hence $\gamma^{-1}\in \operatorname{Stab}^{\mathrm{ess}}(x)$. Thus $\operatorname{Stab}^{\mathrm{ess}}(x)$ is a subgroup of $\mathcal{G}_{\rho_X(x)}^{\rho_X(x)}$.
\end{proof}

We recall the definition of continuous orbit equivalence for two groupoid actions.

\begin{definition}(\cite{Q})\label{def33} We say two groupoid actions $\mathcal{G}\curvearrowright X$ and $\mathcal{H}\curvearrowright Y$ are  \emph{continuously orbit equivalent} ( abbr. COE), if there exist a homeomorphism $\varphi: X\rightarrow Y$ with inverse $\psi$, and continuous maps $a:\mathcal{G}\ast X \rightarrow \mathcal{H}$, $b:\mathcal{H}\ast Y \rightarrow \mathcal{G}$ such that
\begin{enumerate}
\item[(i)] for all $(\gamma,x)\in \mathcal{G}\ast X$, we have $a(\gamma,x)\in\mathcal{H}_{\rho_Y(\varphi(x))}$ and $\varphi(\gamma\cdot x)=a(\gamma,x)\cdot\varphi(x)$;
\item[(ii)] for all $(\alpha,y)\in \mathcal{H}\ast Y$, we have $b(\alpha,y)\in\mathcal{G}_{\rho_X(\psi(y))}$ and $\psi(\alpha\cdot y)=b(\alpha,y)\cdot\psi(y)$.
\end{enumerate}
\end{definition}

\begin{definition}\label{def34}
Let $\mathcal{G}\curvearrowright X$ and $\mathcal{H}\curvearrowright Y$ be two groupoid actions. For a continuous map $a:\mathcal{G}\ast X \rightarrow \mathcal{H}$ and a homeomorphism $\varphi:X\rightarrow Y$, the pair $(\varphi,a)$ is said to \emph{preserve stabilisers} if the map $\gamma\in \operatorname{Stab}(x)\rightarrow a(\gamma,x)\in\operatorname{Stab}(\varphi(x))$ is a (well-defined) bijection, and $(\varphi,a)$ is said to \emph{preserve essential stabilisers} if the map $\operatorname{Stab}^{ess}(x)\rightarrow \operatorname{Stab}^{ess}(\varphi(x))$ is a (well-defined) bijection. Furthermore, if $(\varphi,a)$ is also an orbit morphism, then $(\varphi,a)$ is called a \emph{stabiliser-preserving and  essential stabilisers-preserving orbit morphism}, respectively.
\end{definition}

\begin{theorem}\label{th32}
Let $\mathcal{G}\curvearrowright X$ and $\mathcal{H}\curvearrowright Y$ be two groupoid actions of \'etale groupoids on locally compact Hausdorff spaces. The following are equivalent:
\begin{enumerate}
\item[(i)] $\mathcal{G}\curvearrowright X$ and $\mathcal{H}\curvearrowright Y$ are isomorphic in $\mathrm{GS}$;
\item[(ii)] $\mathcal{G}\ltimes X$ and $\mathcal{H}\ltimes Y$ are isomorphic as \'etale groupoids;
\item[(iii)] $\mathcal{G}\curvearrowright X$ and $\mathcal{H}\curvearrowright Y$ are continuous orbit equivalent via $(\varphi,a,b)$, where $(\varphi,a)$ is an essential stabiliser-preserving orbit morphism;

\item[(iv)] $\mathcal{G}\curvearrowright X$ and $\mathcal{H}\curvearrowright Y$ are continuous orbit equivalent via $(\varphi,a,b)$, where $(\varphi,a)$ is a stabiliser-preserving orbit morphism.
\end{enumerate}
\end{theorem}

\begin{proof}
The functor $F$ in Theorem \ref{th31} is fully faithful, which implies that (i) and (ii) are equivalent.

{\bf For (ii) $\Rightarrow$ (iii)}, assume that $\Lambda: \mathcal{G}\ltimes X\rightarrow \mathcal{H}\ltimes Y$ is an isomorphism. Let $\varphi$ be the restriction of $\Lambda$ to the unit space $X$, and define $a=c_1\Lambda$, $b=c_2\Lambda^{-1}$, where $c_1(\sigma,y)=\sigma$ for $(\sigma,y)\in \mathcal{H}\ltimes Y$, $c_2(\gamma,x)=\gamma$ for $(\gamma,x)\in \mathcal{G}\ltimes X$. Then $\varphi$ is a homeomorphism from $X$ onto $Y$, $a:\mathcal{G}\ltimes X \rightarrow \mathcal{H}$ and $b:\mathcal{H}\ltimes Y \rightarrow \mathcal{G}$ are continuous groupoid homomorphisms. One checks that $\mathcal{G}\curvearrowright X$ and $\mathcal{H}\curvearrowright Y$ are continuous orbit equivalent via $(\varphi,a,b)$. Moreover, $a(b(\sigma,y),\varphi^{-1}(y))=\sigma$ for each $(\sigma,y)\in \mathcal{H}\ltimes Y$, and $b(a(\gamma,x),\varphi(x))=\gamma$ for $(\gamma,x)\in \mathcal{G}\ltimes X$.
It remains to show that, for each $x\in X$, the map $a_x: \gamma\in\operatorname{Stab}^{ess}(x)\rightarrow a(\gamma,x)\in\operatorname{Stab}^{ess}(\varphi(x))$ is a bijection.

For $\gamma\in \operatorname{Stab}^{ess}(x)$, there exist an open bisection neighbourhood $U$ of $\gamma$ and a subset $V\subseteq \rho_X^{-1}(s(U))$ containing $x$ such that $(\gamma,x)\in U\ast V$ and $\gamma'\cdot x'=x'$ for all $(\gamma',x')\in U\ast V$.
Since $b$ is continuous at $(a(\gamma,x),\varphi(x))$ and $b(a(\gamma,x),\varphi(x))=\gamma$, for the open bisection $U$, there exist an open bisection neighbourhood $W$ of $a(\gamma,x)$ and an open neighbourhood $V'(\subseteq V)$ of $x$ such that $(a(\gamma,x),\varphi(x))\in W\ast \varphi(V')$ and $b(\sigma,\varphi(x'))\in U$ for all $(\sigma,\varphi(x'))\in W\ast \varphi(V')$. By the choice of $U$ and $V$, it follows from the fact $(b(\sigma,\varphi(x')), x')\in U\ast V'$ that $b(\sigma,\varphi(x'))\cdot x'=x'$ for each $(\sigma,\varphi(x'))\in W\ast \varphi(V')$, which implies that
$a(\gamma,x)\in \operatorname{Stab}^{ess}(\varphi(x))$.

Suppose that $a(\gamma_1,x)=a(\gamma_2,x)$ for $\gamma_1, \gamma_2\in \operatorname{Stab}^{ess}(x)$. Then $\gamma_1=b(a(\gamma_1,x),\varphi(x))=b(a(\gamma_2,x),\varphi(x))=\gamma_2$. Thus, $a_x$ is injective. For $\eta\in \operatorname{Stab}^{ess}(\varphi(x))$, the same argument as above proves that $b(\eta,\varphi(x))\in \operatorname{Stab}^{ess}(x)$ and $\eta=a(b(\eta,\varphi(x)),x)$. Therefore, $a_x$ is surjective.

{\bf For (iii) $\Rightarrow$ (iv)}, assume that $(\varphi,a,b)$ is given in (iii). We first claim that $a^{-1}(\mathcal{H}^{(0)})=\{(\rho_X(x),x): x\in X\}$. Note that $a$ satisfies the cocycle condition. It suffices to show that, for $(\gamma,x)\in \mathcal{G}\ast X$,  if $a(\gamma,x)=\rho_Y(\varphi(x))\in \mathcal{H}^{(0)}$, then $\gamma=\rho_X(x)$.

In fact, by the continuity of $a$, there exist an open bisection neighbourhood $U$ of $\gamma$ and an open neighbourhood $V$ of $x$ such that $(\gamma,x)\in U\ast V$ and $a(U\ast V)\subseteq \mathcal{H}^{(0)}$. Hence, for each $(\gamma',x')\in U\ast V$, we have $a(\gamma',x')\in \mathcal{H}^{(0)}$, which implies that $\gamma'\cdot x'=b(a(\gamma',x'),\varphi(x'))\cdot x'=x'$. Thus $\gamma\in \operatorname{Stab}^{ess}(x)$. Since $a_x(\gamma)=a_x(\rho_X(x))$ and $a_x: \operatorname{Stab}^{ess}(x)\rightarrow \operatorname{Stab}^{ess}(\varphi(x))$ is injective, we have $\gamma=\rho_X(x)\in \mathcal{G}^{(0)}$. This proves the claim.

Fix $x\in X$. Clearly, $a_x(\operatorname{Stab}(x))\subseteq \operatorname{Stab}(\varphi(x))$.  For $\gamma_1, \gamma_2\in \operatorname{Stab}(x)$ and $a(\gamma_1,x)=a(\gamma_2,x)$, one gets that $(\gamma_1^{-1},\gamma_2)\in \mathcal{G}^{(2)}$ and
$$a(\gamma_1^{-1}\gamma_2,x)=a(\gamma_1^{-1},\gamma_2\cdot x)a(\gamma_2,x)=a(\gamma_1^{-1},\gamma_1\cdot x)a(\gamma_1,x)=a(\gamma_1^{-1}\gamma_1,x)=a(\rho_X(x),x)\in \mathcal{H}^{(0)}.$$
By the preceding claim, we can conclude that $\gamma_1^{-1}\gamma_2\in \mathcal{G}^{(0)}$, this leads to $\gamma_1=\gamma_2$. Thus $a_x$ is injective on $\operatorname{Stab}(x)$.

Next, we prove that $a_x: \operatorname{Stab}(x)\rightarrow \operatorname{Stab}(\varphi(x))$ is surjective. To begin with, for $\eta\in \operatorname{Stab}(\varphi(x))$, we show that $\eta^{-1}a(b(\eta,\varphi(x)),x)\in \operatorname{Stab}^{ess}(\varphi(x))$.

Given an open bisection neighbourhood $W$ of $a(b(\eta,\varphi(x)),x)$. Since $a$ is continuous, there exist an open bisection $U$ of $b(\eta,\varphi(x))$, an open neighbourhood $V$ of $x$ and a continuous map $\xi_1: V\rightarrow U$ such that $\xi_1(x)=b(\eta,\varphi(x))$, $U\ast V=\{(\xi_1(x'),x'):x'\in V\}$ and $a(\xi_1(x'),x')\in W$ for all $x'\in V$. Together with the continuity of $b$, for the above bisection $U$, there exist an open bisection $W_\eta$ of $\eta$, an open neighbourhood $V'\subseteq V$ of $x$ and a continuous map $\xi_2: V'\rightarrow W_\eta$ such that $\xi_2(x)=\eta$, $W_\eta\ast \varphi(V')=\{(\xi_2(x'),\varphi(x')):x'\in V'\}$ and $b(\xi_2(x'),\varphi(x'))\in U$ for all $x'\in V'$. Then, for each $x'\in V'$, we have $b(\xi_2(x')),\varphi(x')\in U$ and $a(b(\xi_2(x'),\varphi(x')),x')\in W$. Note  that $a(b(\xi_2(x'),\varphi(x')),x')\cdot\varphi(x')=\xi_2(x')\cdot\varphi(x')$.  We obtain $$\xi_2(x')^{-1}a(b(\xi_2(x'),\varphi(x')),x')\cdot\varphi(x')=\varphi(x')$$ for all $x'\in V'$.
Let $\xi(x')=\xi_2(x')^{-1}a(b(\xi_2(x'),\varphi(x')),x')$ for $x'\in V'$.
Then $\xi:V'\rightarrow W_\eta^{-1}W$ is a continuous map and $\xi(x')\cdot\varphi(x')=\varphi(x')$ for all $x'\in V'$. Since $s(\xi(x))=\rho_Y(\varphi(x'))$ for all $x'\in V'$, $\varphi(V')\subseteq\rho_Y^{-1}(s(W_\eta^{-1}W))$. Moreover, $\varphi(x)\in\varphi(V')$ and $\eta^{-1}a(b(\eta,\varphi(x)),x)\in W_\eta^{-1}W$. It follows that $(W_\eta^{-1}W)\ast\varphi(V')=\{(\xi(x'),\varphi(x')):x'\in V'\}$ is an open bisection of $(\eta^{-1}a(b(\eta,\varphi(x)),x),\varphi(x))$. Therefore, $\eta^{-1}a(b(\eta,\varphi(x),x))\in \operatorname{Stab}^{ess}(\varphi(x))$.

Since $a_x$ is surjective from $\operatorname{Stab}^{ess}(x)$ onto $\operatorname{Stab}^{ess}(\varphi(x))$, there exists $\gamma\in \operatorname{Stab}^{ess}(x)$ such that $\eta^{-1}a(b(\eta,\varphi(x)),x)=a(\gamma,x)$. Then $\eta=a(b(\eta,\varphi(x)),x)a(\gamma,x)^{-1}=a(b(\eta,\varphi(x))\gamma^{-1},x)$. Set $\tau=b(\eta,\varphi(x))\gamma^{-1}$. One checks that $b(\eta,\varphi(x))\in \operatorname{Stab}(x)$, thus $\tau\in \operatorname{Stab}(x)$. Consequently, $a_x$ is surjective on $\operatorname{Stab}(x)$.

{\bf For (iv) $\Rightarrow$ (i)}, assume that $(\varphi,a,b)$ satisfies (iv). Then $(\varphi,a)\in \mathrm{Hom}(\mathcal{G}\curvearrowright X, \mathcal{H}\curvearrowright Y)$. It suffices to show that it is an isomorphism in $\mathrm{GS}$. In view of Proposition \ref{pro32}, this reduces to showing that the map $a_x:\mathcal{G}_{\rho_X(x)}\rightarrow \mathcal{H}_{\rho_Y(\varphi(x))}$ is a bijection for any $x\in X$.

Assume that $a(\gamma_1,x)=a(\gamma_2,x)$ for $\gamma_1,\gamma_2\in\mathcal{G}_{\rho_X(x)}$. Then
$\varphi(\gamma_1\cdot x)=a(\gamma_1,x)\cdot \varphi(x)=a(\gamma_2,x)\cdot \varphi(x)=\varphi(\gamma_2\cdot x)$.
  It follows that $\gamma_1\cdot x=\gamma_2\cdot x$, and thus $r(\gamma_1)=\rho_X(\gamma_1\cdot x)=\rho_X(\gamma_2\cdot x)=r(\gamma_2)$. Therefore $(\gamma_1^{-1},\gamma_2)\in \mathcal{G}^{(2)}$ and $\gamma_1^{-1}\gamma_2\in \operatorname{Stab}(x)$. Note that $a$ satisfies the cocycle condition, we have
\begin{align*}
a(\gamma_1^{-1}\gamma_2,x)=& \ a(\gamma_1^{-1},\gamma_2\cdot x)a(\gamma_2,x)=a(\gamma_1^{-1},\gamma_1\cdot x)a(\gamma_1,x)\\
= & \ a(\gamma_1^{-1}\gamma_1,x)=a(s(\gamma_1),x)=a(\rho_X(x),x).
\end{align*}
 Since $a_x$ is injective on the set $\operatorname{Stab}(x)$, we have $\gamma_1^{-1}\gamma_2=\rho_X(x)$, so $\gamma_1=\gamma_2$. Thus $a_x$ is injective.

For $\alpha\in \mathcal{H}_{\rho_Y(\varphi(x))}$, we have $\alpha\cdot \varphi(x)=a(b(\alpha,\varphi(x)),x))\cdot \varphi(x)$. Hence $a(b(\alpha,\varphi(x)),x))^{-1}\alpha \in \operatorname{Stab}(\varphi(x))$. Since $a_x$ is a surjective from $\operatorname{Stab}(x)$ onto $\operatorname{Stab}(\varphi(x))$, there exists $\gamma\in \operatorname{Stab}(x)$ such that $a(\gamma,x)=a(b(\alpha,\varphi(x)),x))^{-1}\alpha$. Note that
$s(b(\alpha,\varphi(x)))=\rho_X(x)=r(\gamma)$, we have $(b(\alpha,\varphi(x)),\gamma)\in \mathcal{G}^{(2)}$. As $a$ satisfies the cocycle condition, $$a(b(\alpha,\varphi(x))\gamma,x)=a(b(\alpha,\varphi(x)),x)a(\gamma,x)=\alpha.$$ Set $\sigma=b(\alpha,\varphi(x))\gamma$. Then $\sigma\in \mathcal{G}_{\rho_X(x)}$ and $a(\sigma,x)=\alpha$. Consequently, $a_x$ is a surjection.\end{proof}

\begin{remark}
When $\Gamma\curvearrowright X$ and $\Lambda \curvearrowright Y$ are actions of countable discrete groups on locally compact Hausdorff spaces, items (ii)-(iv) of the preceding theorem coincide exactly with the corresponding parts of  \cite[Proposition 9.4]{TM}.
\end{remark}

\begin{definition}(\cite{Q})\label{def35}
A groupoid action $\mathcal{G}\curvearrowright X$ is called \emph{topologically free} if
$\{x\in X: \operatorname{Stab}(x)=\{\rho_X(x)\}\}$ is dense in $X$.
\end{definition}

\begin{remark}\label{re34} Recall that an \'{e}tale groupoid is topologically principal if the set of all units with trivial isotropy are dense in its unit space. Hence the topological freeness of $\mathcal{G}\curvearrowright X$ is equivalent to the topological principality of $\mathcal{G}\ltimes X$. From \cite{AS}, if an \'{e}tale groupoid is topologically principal, then it is effective in the sense that the interior of its isotropy subgroupoid is its unit space. For the second countable \'{e}tale groupoids, both notions of topological principality and effectiveness are consistent. Observe that $\operatorname{Iso}(\mathcal{G}\ltimes X)^\circ=\cup_{x\in X}(\operatorname{Stab}^{ess}(x)\times \{x\})$. Consequently, $\mathcal{G}\ltimes X$ is effective if and only if $\operatorname{Stab}^{ess}(x)=\{\rho_X(x)\}$ for all $x\in X$. We have the following corollary which is derived from \cite[Theorem 3.3]{TM} and lemma.\end{remark}

\begin{corollary} For two actions $\mathcal{G}\curvearrowright X$ and $\mathcal{H}\curvearrowright Y$, we assume that $\mathcal{G}$, $\mathcal{H}$, $X$ and $Y$ are second countable. If $\operatorname{Stab}^{ess}(x)$ and $\operatorname{Stab}^{ess}(y)$ are torsion-free and abelian for each $x\in X$ and $y\in Y$, then the statements (i), (ii), (iii) and (iv) in Theorem \ref{th32} are equivalent to the following statement:
\begin{enumerate}
\item[(v)] there is a $C^*$-isomorphism $\Phi: C_r^*(\mathcal{G}\ltimes X)\rightarrow C_r^*(\mathcal{H}\ltimes Y)$ such that $\Phi(C_0(X))=C_0(Y)$.
\end{enumerate}
\end{corollary}

\begin{lemma}\label{le35} If an action $\mathcal{G}\curvearrowright X$ is topologically free, then $\operatorname{Stab}^{ess}(x)=\{\rho_X(x)\}$ for all $x\in X$. Moreover, if $\mathcal{G}$ and $X$ are second countable, then the converse of this statement also holds.
\end{lemma}

When two actions $\mathcal{G}\curvearrowright X$ and $\mathcal{H}\curvearrowright Y$ are topologically free and continuously orbit equivalent via $(\varphi,a,b)$, it follows from \cite[Lemma 4.9]{Q} that $a$ satisfies the cocycle condition (ii) in Definition \ref{def31}, thus the previous lemma implies that $(\varphi,a)$ is automatically an essential stabiliser-preserving orbit morphism.
Hence we have the following corollary, which is also a result in \cite{Q}.

\begin{corollary}\label{co31} If $\mathcal{G}\curvearrowright X$ and $\mathcal{H}\curvearrowright Y$ are topologically free, then
they are isomorphic in $\mathrm{GS}$, if and only if they are continuous orbit equivalent, if and only if their transformation groupoids $\mathcal{G}\ltimes X$ and $\mathcal{H}\ltimes Y$ are isomorphic as \'etale groupoids. If $\mathcal{G}$, $\mathcal{H}$, $X$ and $Y$ are second countable, then these statements hold  if and only if there is a $C^*$-isomorphism $\varphi: C_r^*(\mathcal{G}\ltimes X)\rightarrow C_r^*(\mathcal{H}\ltimes Y)$ such that $\Phi(C_0(X))=C_0(Y)$.
\end{corollary}

Below we provide an example showing that two continuously orbit equivalent groupoid actions are not necessarily isomorphic in the category $\mathrm{GS}$, which also shows that the topological freeness conditions in the above corollary cannot be removed.

\begin{example}\label{ex31}
Let $\mathcal{G}\curvearrowright \mathcal{G}^{(0)}$ be the canonical action of an \'{e}tale groupoid $\mathcal{G}$ on its unit space, and let $\Gamma \curvearrowright X$ be a trivial action of a nontrivial countable group $\Gamma$ on a locally compact space $X$ , i.e., $g\cdot x=x$ for $(g,x)\in \Gamma \ltimes X$. Let $e$ be the identity of $\Gamma$. As in Example \ref{ex1} (4), $(\mathcal{G}\times\Gamma)\curvearrowright (\mathcal{G}^{(0)}\times X)$ and $(\mathcal{G}\times\{e\})\curvearrowright (\mathcal{G}^{(0)}\times X)$ are two groupoid actions with anchor maps $\rho_1:(u,x)\in \mathcal{G}^{(0)}\times X \mapsto (u,e)\in \mathcal{G}^{(0)}\times\{e\}$ and $\rho_2:(v,y)\in \mathcal{G}^{(0)}\times X \mapsto (v,e)\in \mathcal{G}^{(0)}\times\{e\}$.

Let $\varphi$ be the identity map on $\mathcal{G}^{(0)} \times X$. Define $$a:((\gamma, g),(s(\gamma),x))\in (\mathcal{G}\times\Gamma)\ast (\mathcal{G}^{(0)}\times X)\mapsto (\gamma,e)\in \mathcal{G}\times\{e\}$$ and $$b:((\gamma,e),(s(\gamma),y))\in (\mathcal{G}\times\{e\})\ast (\mathcal{G}^{(0)}\times X)\mapsto (\gamma,e)\in \mathcal{G}\times\Gamma.$$ One checks that $(\mathcal{G}\times\Gamma)\curvearrowright (\mathcal{G}^{(0)}\times X)$ and $(\mathcal{G}\times\{e\})\curvearrowright (\mathcal{G}^{(0)}\times X)$ are continuous orbit equivalent via $(\varphi,a,b)$.

Let $\mathcal{L}=(\mathcal{G}\times\Gamma)\ltimes (\mathcal{G}^{(0)}\times X)$ and $\mathcal{K}=(\mathcal{G}\times\{e\})\ltimes (\mathcal{G}^{(0)}\times X)$ be the corresponding transformation groupoids. For arbitrary $(u,x)\in \mathcal{L}^{(0)}=\mathcal{G}^{(0)}\times X$ and $(v,z)\in \mathcal{K}^{(0)}$, one can check that both of the isotropy groups $\mathcal{L}_{(u,x)}^{(u,x)}$ and $\mathcal{K}_{(v,y)}^{(v,y)}$ are isomorphic to $\mathcal{G}_u^u\times\Gamma$ and $\mathcal{G}_v^v\times\{e\}$ as groups, respectively. Noting that $\Gamma$ is nontrivial, we have that $\mathcal{L}$ and $\mathcal{K}$ are not isomorphic, thus $(\mathcal{G}\times\Gamma)\curvearrowright (\mathcal{G}^{(0)}\times X)$ and $(\mathcal{G}\times\{e\})\curvearrowright (\mathcal{G}^{(0)}\times X)$ are not isomorphic in  $\mathrm{GS}$. Note that
$(\mathcal{G}\times\Gamma)\curvearrowright (\mathcal{G}^{(0)}\times X)$ is not topologically free. Hence the topological freeness conditions in Corollary \ref{co31} cannot be removed.
\end{example}

\section{categorical isomorphism rigidity}
We first give the following definition.

\begin{definition}(\cite{Q})\label{def41}
We say that two continuous groupoid actions $\mathcal{G}\curvearrowright X$ and $\mathcal{H}\curvearrowright Y$ are \emph{conjugate} if there exists a homeomorphism $\varphi: X \rightarrow Y$ and a groupoid isomorphism $\Lambda: \mathcal{G} \rightarrow \mathcal{H}$ such that  $\Lambda(\gamma)\in\mathcal{H}_{\rho_Y(\varphi(x))}$ and $\varphi(\gamma\cdot x)=\Lambda(\gamma)\cdot\varphi(x)$ for all $(\gamma,x)\in \mathcal{G}\ast X$.
\end{definition}

By the definition, if $\mathcal{G}\curvearrowright X$ and $\mathcal{H}\curvearrowright Y$ are conjugate via $\varphi$ and $\Lambda$, then the map $(\gamma,x)\in \mathcal{G}\ltimes X\mapsto (\Lambda(\gamma),\varphi(x))\in \mathcal{H}\ltimes Y$ defines an isomorphism between the associated transformation groupoids. Hence these two actions are isomorphic in $\mathrm{GS}$. The following example shows that the converse does not hold.

\begin{example}\label{ex41}
Let $\mathcal{G}=\Gamma\ltimes X$ be the transformation groupoid associated to a group action $\Gamma\curvearrowright X$. From Example \ref{ex1} (2), we have an action $\mathcal{G}\curvearrowright X$ as follows
$$(g,x)\cdot x=gx \ \ \mbox{for}\ \  (g,x)\in\mathcal{G}.$$
In this case, $\mathcal{G}\ltimes X\cong \Gamma\ltimes X$. Hence $\mathcal{G}\curvearrowright X$ and $\Gamma\curvearrowright X$ are isomorphic in $\mathrm{GS}$. But these two actions are not conjugate, since $\mathcal{G}$ and $\Gamma$ are not isomorphic as groupoids.
\end{example}

 Hence, conjugacy is a stronger notion than isomorphism, thus than continuous orbit equivalence, in $\mathrm{GS}$. In \cite{LXG}, Li obtained a seminal result concerning continuous orbit equivalence rigidity for group actions, which asserts that, for two topologically free and continuously orbit equivalent actions  $G\curvearrowright X$ and $H \curvearrowright Y$ of countable groups on compact spaces, if $G$ is torsion-free and amenable, and $G\curvearrowright X$ is continuous $H$-cocycle rigid, then $G\curvearrowright X$ and $H \curvearrowright Y$ are conjugate. As for groupoid actions, Qiang in \cite{Q} showed that if $\mathcal{G}\curvearrowright X$ and $\mathcal{H}\curvearrowright Y$ are two topologically free and continuously orbit equivalent actions for which every fiber of the anchor maps $\rho_X: X\rightarrow \mathcal{G}^{(0)}$ and $\rho_Y: Y\rightarrow \mathcal{H}^{(0)}$ is connected, then these two groupoid actions are conjugate.
In this section, we study the isomorphism rigidity of groupoid actions on compact Hausdorff spaces in the category $\mathrm{GS}$ and establish several more general results. We assume that the base spaces $X$ and $Y$ of the groupoid actions are compact. Thus, for a groupoid action $\mathcal{G}\curvearrowright X$, the \'{e}tale groupoid $\mathcal{G}$ has compact unit space, since the corresponding anchor map is surjective.


The following definitions are motivated by \cite{LXG}.

\begin{definition}\label{def42}
Given an \'{e}tale groupoid action $\mathcal{G}\curvearrowright X$ and an \'{e}tale groupoid $\mathcal{H}$, a continuous map $a:\mathcal{G}\ast X \rightarrow \mathcal{H}$ is said to be a \emph{continuous $\mathcal{H}$-cocycle} for $\mathcal{G}\curvearrowright X$, if for all $(\gamma_1,\gamma_2)\in \mathcal{G}^{(2)}$ and $(\gamma_2,x)\in \mathcal{G}\ast X$, we have $(a(\gamma_1,\gamma_2\cdot x), a(\gamma_2,x))\in \mathcal{H}^{(2)}$ and $a(\gamma_1\gamma_2,x)=a(\gamma_1,\gamma_2\cdot x)a(\gamma_2,x)$.
\end{definition}

\begin{definition}\label{def43}
Two $\mathcal{H}$-cocycles $a$ and $a'$ for $\mathcal{G}\curvearrowright X$ are said to be  \emph{continuously cohomologous} if there is a continuous map $u:X \rightarrow \mathcal{H}$ such that
\begin{enumerate}
\item[(i)] $s(u(x))=a'(\rho_X(x),x)$ for all $x\in X$;
\item[(ii)] $a(\gamma,x)=u(\gamma\cdot x)a'(\gamma,x)u(x)^{-1}$ for all $(\gamma,x)\in \mathcal{G}\ast X$.
\end{enumerate}
\end{definition}

\begin{remark}\label{re41}
(1) By the definition, each continuous $\mathcal{H}$-cocycle $a$ for $\mathcal{G}\curvearrowright X$ is indeed a groupoid homomorphism from $\mathcal{G}\ltimes X$ into $\mathcal{H}$. In the above definition, since $s(u(x))=a'(\rho_X(x),x)$ for all $x\in X$, we have $s(u(\gamma \cdot x))=a'(\rho_X(\gamma\cdot x),\gamma\cdot x)=r(a'(\gamma, x))$ and $s(a'(\gamma, x))=a'(\rho_X(x),x)=s(u(x))$ for all $(\gamma, x)\in \mathcal{G}\ast X$. Hence the right hand of the equation in (ii) is well-defined. In this case, we have $a(\rho_X(x),x) = r(u(x))$ for all $x\in X$.

(2) Each  groupoid homomorphism $\Lambda$ from $\mathcal{G}$ into $\mathcal{H}$ induces a continuous $\mathcal{H}$-cocycle for $\mathcal{G}\curvearrowright X$, defined by   $(\gamma, x)\in \mathcal{G} \ast X \mapsto \Lambda(\gamma)\in \mathcal{H}$.  We continue to denote this  $\mathcal{H}$-cocycle by $\Lambda$.
\end{remark}

\begin{definition}\label{def44} A groupoid homomorphism $\Lambda:\mathcal{G}\rightarrow \mathcal{H}$ is said to be strong if the restriction $\Lambda|_{\mathcal{G}^{(0)}}:\mathcal{G}^{(0)}\rightarrow \mathcal{H}^{(0)}$ is a homeomorphism.
\end{definition}

 The following lemma is a well-known observation.

\begin{lemma}\label{le41} If $\Lambda:\mathcal{G} \rightarrow \mathcal{H}$ is a strong groupoid homomorphism, then $\Lambda$ is an open map. Moreover, if $\Lambda$ is also injective, then $\Lambda(\mathcal{G})$ is an open wide subgroupoid of $\mathcal{H}$.
\end{lemma}

\begin{proof}
Let $U\subseteq \mathcal{G}$ be an arbitrary open bisection. Define $\tau=\Lambda\circ(s|_U)^{-1}\circ(\Lambda|_{\mathcal{G}^{(0)}})^{-1}|_{\Lambda(s(U))}$. Then $\tau:\Lambda(s(U))\rightarrow \Lambda(U)$ is a continuous surjection. By calculation, we have $\tau\circ s=id_{\Lambda(U)}$.

To see $\Lambda(U)\subseteq \mathcal{H}$ is open, for $\sigma\in \Lambda(U)$, let $\sigma=\Lambda(\gamma)$ for $\gamma\in U$. Since the source map $s$ is continuous at $\sigma$ and $s(\sigma)\in s(\Lambda(U))=\Lambda(s(U))$, there exists an open bisection neighbourhood $V$ of $\sigma$ such that $s(V)\subseteq\Lambda(s(U))$. Then $\tau(s(V))\subseteq \tau(\Lambda(s(U)))=\Lambda(U)$, which means that $V\subseteq \Lambda(U)$.

If $\Lambda$ is also injective, then $\Lambda(\mathcal{G})$ is a subgroupoid of $\mathcal{H}$. And $\Lambda(\mathcal{G})^{(0)}=\mathcal{G}^{(0)}$. Thus $\Lambda(\mathcal{G})$ is an open wide subgroupoid of $\mathcal{H}$.
\end{proof}

\begin{definition}\label{def45} An action $\mathcal{G}\curvearrowright X$ is called to be \emph{$\mathcal{H}$-cocycle rigid}, if every continuous $\mathcal{H}$-cocycle for $\mathcal{G}\curvearrowright X$ is continuously cohomologous to a strong groupoid homomorphism from $ \mathcal{G}$ into $\mathcal{H}$.
\end{definition}

\begin{remark}\label{re42} When $\mathcal{G}$ and $\mathcal{H}$ are countable discrete groups, the above definition reduces to the usual group-valued continuous cocycle rigidity given by Li (\cite{LXG}).
\end{remark}

The following result is similar to \cite[Proposition 4.4]{LXG}.

\begin{proposition}\label{pro41}
Suppose that $\mathcal{G}\curvearrowright X$ and $\mathcal{H}\curvearrowright Y$ are isomorphic in the category $\mathrm{GS}$ via $(\varphi,a)$. If the cocycle $a$ is continuously cohomologous to a groupoid isomorphism $\Lambda:\mathcal{G} \rightarrow \mathcal{H}$,  then $\mathcal{G}\curvearrowright X$ and $\mathcal{H}\curvearrowright Y$ are conjugate.
\end{proposition}

\begin{proof}
Let $(\psi,b)\in \mathrm{Hom}(\mathcal{H}\curvearrowright Y, \mathcal{G}\curvearrowright X)$ be an inverse of $(\varphi,a)$ in $\mathrm{GS}$. By the hypothesis, there is a continuous map $u:X \rightarrow \mathcal{H}$ satisfying $s(u(x))=\Lambda(\rho_X(x))$ for all $x\in X$ and $a(\gamma,x)=u(\gamma \cdot x)\Lambda(\gamma)u(x)^{-1}$ for all $(\gamma,x)\in \mathcal{G}\ast X$. Then $s(u(x)^{-1})=a(\rho_X(x),x)=\rho_Y(\varphi(x))$. Thus $u(x)^{-1}\varphi(x)$ is well-defined. Define $\widetilde{\varphi}(x)=u(x)^{-1}\varphi(x)$ for $x\in X$. Then $\widetilde{\varphi}$ is a continuous map from $X$ into $Y$. Moreover, $\rho_Y(\widetilde{\varphi}(x))=s(u(x))=\Lambda(\rho_X(x))=s(\Lambda(\gamma))$ for $x\in X$. For $(\gamma,x)\in \mathcal{G}\ast X$, we have $$\widetilde{\varphi}(\gamma\cdot x)=u(\gamma\cdot x)^{-1}\varphi(\gamma\cdot x)=u(\gamma\cdot x)^{-1}a(\gamma, x)\varphi(x)=\Lambda(\gamma)u(x)^{-1}\varphi(x)=\Lambda(\gamma)\widetilde{\varphi}(x).$$

We now prove that $\widetilde{\varphi}$ is a homeomorphism. Define $w(y)=\Lambda^{-1}(u(\psi(y)))$ for $y\in Y$. Then $w$ is a continuous map from $Y$ into $\mathcal{G}$. Furthermore, $s(w(y))=\Lambda^{-1}(s(u(\psi(y))))=\Lambda^{-1}(\Lambda(\rho_X(\psi(y))))=\rho_X(\psi(y))$ for $y\in Y$. Define $\widetilde{\psi}(y)=w(y)\psi(y)$ for $y\in Y$.
Note that $a(b(\eta,y),\psi(y))=\eta$ for $(\eta,y)\in \mathcal{H}\ast Y$, it follows that $\eta=u(\psi(\eta\cdot y))\Lambda(b(\eta,y))u(\psi(y))^{-1}$.
Hence,
$$\widetilde{\psi}(\eta\cdot y)=\Lambda^{-1}(u(\psi(\eta\cdot y)))\psi(\eta\cdot y)=\Lambda^{-1}(\eta)\Lambda^{-1}(u(\psi(y)))b(\eta,y)^{-1} \psi(\eta\cdot y)=\Lambda^{-1}(\eta) \widetilde{\psi}(y).$$
For $x\in X$, by calculation, we have
$$\widetilde{\psi}(\widetilde{\varphi}(x)) = \widetilde{\psi}(u(x)^{-1}\varphi(x))=\Lambda^{-1}(u(x)^{-1})\widetilde{\psi}(\varphi(x))=\Lambda^{-1}(u(x))^{-1}\Lambda^{-1}(u(\psi(\varphi(x))))x=x.$$
For $y\in Y$, let $y=\varphi(x)$. Then $\widetilde{\varphi}(\widetilde{\psi}(y)) = \widetilde{\varphi}(\Lambda^{-1}(u(\psi(y)))\psi(y))
= u(\psi(y))\widetilde{\varphi}(\psi(y))=\varphi(\psi(y))=y.$
Hence, $\widetilde{\psi}$ is the inverse of $\widetilde{\varphi}$.
\end{proof}

Using the above proposition, we are now ready to discuss the categorical isomorphism rigidity for groupoid actions.

\begin{proposition}\label{pro42}
Let $\mathcal{G}\curvearrowright X$ and $\mathcal{H}\curvearrowright Y$ be isomorphic in the category $\mathrm{GS}$ via $(\varphi,a)$. Suppose the cocycle $a$ is continuously cohomologous to a groupoid homomorphism $\Lambda:\mathcal{G} \rightarrow \mathcal{H}$. If each isotropy group $\mathcal{G}_v^v$ is torsion-free for $v\in\mathcal{G}^{(0)}$ and $\Lambda|_{\mathcal{G}^{(0)}}:\mathcal{G}^{(0)}\rightarrow \mathcal{H}^{(0)}$ is injective, then $\Lambda$ is injective.
\end{proposition}
\begin{proof}
Let $u:X\rightarrow \mathcal{H}$ be a continuous map for which $a$ and $\Lambda$ are cohomologous.
Then $s(u(x))=\Lambda(\rho_X(x))$ for all $x\in X$ and $a(\gamma,x)=u(\gamma\cdot x)\Lambda(\gamma)u(x)^{-1}$ for all $(\gamma,x)\in \mathcal{G}\ast X$. For a fixed $v\in \mathcal{G}^{(0)}$, we show that the restriction  $\Lambda|_{\mathcal{G}_v^v}:\mathcal{G}_v^v\rightarrow \mathcal{H}_{\Lambda(v)}^{\Lambda(v)}$ is injective.

Let $\rho_X(x)=v$ for $x\in X$ and set $K_v=u(\rho_X^{-1}(v))$. Note that $\rho_X^{-1}(v)$ is compact in $X$ , so $K_v$ is compact in $\mathcal{H}$. Since $s(u(z))=\Lambda(\rho_X(z))=\Lambda(v)$ for all $z\in \rho_X^{-1}(v)$, we have $K_v\subseteq \mathcal{H}_{\Lambda(v)}$.
The latter is discrete, so $K_v$ is finite.
If $\gamma\in \operatorname{ker}(\Lambda|_{\mathcal{G}_v^v})$, then $\gamma\in \mathcal{G}_v^v$ and $\Lambda(\gamma)=\Lambda(v)\in \mathcal{H}^{(0)}$. Since $\rho_X(\gamma\cdot x)=v$, $a(\gamma,x)=u(\gamma\cdot x)\Lambda(\gamma)u(x)^{-1}=u(\gamma\cdot x)u(x)^{-1}\in K_vu(x)^{-1}$. Hence, $\{a(\gamma,x):\gamma\in \operatorname{ker}(\Lambda|_{\mathcal{G}_v^v})\}$ is contained in $K_vu(x)^{-1}$, thus is  finite. Proposition \ref{pro32} implies $a_x$ is injective, which follows that $\operatorname{ker}(\Lambda|_{\mathcal{G}_v^v})$ is finite. Since $\mathcal{G}_v^v$ is torsion-free, $\operatorname{ker}(\Lambda|_{\mathcal{G}_v^v})=\{v\}$.
Hence $\Lambda|_{\mathcal{G}_v^v}$ is injective.

Let $\Lambda(\gamma_1)=\Lambda(\gamma_2)$ for $\gamma_1,\gamma_2\in \mathcal{G}$. Then $\Lambda(s(\gamma_1))=\Lambda(s(\gamma_2))$ and $\Lambda(r(\gamma_1))=\Lambda(r(\gamma_2))$. Since $\Lambda|_{\mathcal{G}^{(0)}}$ is injective, we have $s(\gamma_1)=s(\gamma_2)$ and $r(\gamma_1)=r(\gamma_2)$.
Hence $\gamma_2^{-1}\gamma_1\in \mathcal{G}_{s(\gamma_1)}^{s(\gamma_1)}$. Note that $\Lambda(\gamma_2^{-1}\gamma_1)=\Lambda(\gamma_2)^{-1}\Lambda(\gamma_1)=s(\Lambda(\gamma_1))=\Lambda(s(\gamma_1))$. Since $\Lambda|_{\mathcal{G}_{s(\gamma_1)}^{s(\gamma_1)}}$ is injective, it follows that
$\gamma_2^{-1}\gamma_1=s(\gamma_1)$. Hence $\gamma_1=\gamma_2$.
\end{proof}

In what follows, we consider a special class of groupoid actions, namely, actions of group bundles. Recall that a groupoid is called a group bundle if $r=s$. In this case, each fiber is a group.

\begin{theorem}\label{th41}
Let $\mathcal{G}$ and $\mathcal{H}$ be \'{e}tale group bundles such that each
fiber of $\mathcal{G}$ is amenable and torsion-free. Suppose that $\mathcal{G}\curvearrowright X$ and $\mathcal{H}\curvearrowright Y$ are isomorphic in the category $\mathrm{GS}$ via $(\varphi,a)$. If the cocycle $a$ is continuously cohomologous to a strong groupoid homomorphism $\Lambda:\mathcal{G} \rightarrow \mathcal{H}$, then $\mathcal{G}\curvearrowright X$ and $\mathcal{H}\curvearrowright Y$ are conjugate.
\end{theorem}

Before proving this theorem, we make the following lemma, whose proof is refer to \cite{LXG}.

\begin{lemma} \label{le42} Let $G$ and $H$ be countable discrete groups and assume that $G$ is amenable. Let $\rho:G\rightarrow H$ be an injective homomorphism. Suppose there exists a bijection $\beta:G\rightarrow H$ such that the set $\{\beta(g)\rho(g)^{-1}: g\in G\}$ is finite. Then $\rho$ is an isomorphism.
\end{lemma}
\begin{proof} Put $K=\{\beta(g)\rho(g)^{-1}:g\in G\}$ and $L=\rho(G)$. Then $K$ is finite and $\beta(g)\in KL$ for all $g\in G$. Since $\rho$ is injective, we have $L$ is amenable. Surjectivity of $\beta$ gives $H=KL$, so $[H:L]<\infty$. In particular, $H$ is also amenable.

We only need to show that $\rho$ is surjective. For otherwise, assume that $L\neq H$. Let $R$ be a finite set of left coset representatives of $L$ in $H$. Since $H$ is amenable, there exists a finite set $F$ of $H$ such that $|F\bigtriangleup sF|<\frac{1}{3|K|}|F|$ for all $s\in R\cup K^{-1}$. Then $|k^{-1}F\bigtriangleup F|\leq \frac{1}{3|K|}|F|$ for all $k\in K$ and $|rF\cap F|>\frac{2}{3}|F|$ for all $r\in R$.

Assume that $|F\cap L|>\frac{2}{3}|F|$. By assumption, there exists $r_0\in R$ with $r_0 L\cap L=\varnothing$.
Then $r_0(F\cap L)\cap(F\cap L)=\varnothing$, and we obtain $|r_0(F\cap L)\cap F|<\frac{1}{3}|F|$. Moreover, $|r_0F\setminus r_0(F\cap L)|=|F\setminus(F\cap L)|<\frac{1}{3}|F|$.
Hence, $$\frac{2}{3}|F|<|r_0F\cap F|\leq|(r_0F\setminus r_0(F\cap L))\cup(r_0(F\cap L)\cap F)|<\frac{1}{3}|F|+\frac{1}{3}|F|=\frac{2}{3}|F|.$$
But this is a contradiction. Therefore, $|F\cap L|\leq\frac{2}{3}|F|$.

Notice that $\beta^{-1}$ is injective and $\beta^{-1}(F)\subseteq \rho^{-1}(\bigcup\limits_{k\in K} k^{-1}F)$. Thus,
$$|F|=|\beta^{-1}(F)|\leq|\rho^{-1}(\bigcup\limits_{k\in K} k^{-1}F)|\leq|\rho^{-1}(F)|+\sum\limits_{k\in K}|k^{-1}F\setminus F|<|F\cap L|+\frac{1}{3}|F|\leq |F|.$$
This leads to a contradiction. Finally, we can derive that $\rho(G)=H$.
\end{proof}

\begin{proof}[\bf Proof of Theorem \ref{th41}.]
Let $u:X\rightarrow \mathcal{H}$ be a continuous map for which $a$ and $\Lambda$ are cohomologous. It follows from Proposition \ref{pro42} that $\Lambda$ is injective.

Let $v\in \mathcal{G}^{(0)}$ be fixed and let $\rho_X(x)=v$ for $x\in X$. Then $\Lambda_v:\gamma\in\mathcal{G}_v\mapsto \Lambda(\gamma)\in\mathcal{H}_{\Lambda(v)}$ is an injective homomorphism. Define $\beta_x:\gamma\in\mathcal{G}_v\mapsto a_x(\gamma)u(x)\in\mathcal{H}_{\Lambda(v)}$. Since $a_x$ is bijective by Proposition \ref{pro32}, we have $\beta_x$ is bijective. Set $K_v=u(\rho_X^{-1}(v))$, and $K_v$ is finite in $\mathcal{H}$. For $\gamma\in \mathcal{G}_v$, one checks that $u(\gamma\cdot x)=\beta_x(\gamma)\Lambda_v(\gamma)^{-1}\in K_v$. Then the set $\{\beta_x(\gamma)\Lambda_v(\gamma)^{-1}: \gamma\in \mathcal{G}_v\}$ is finite.
Note that $\mathcal{G}_v$ and $\mathcal{H}_{\Lambda(v)}$ are countable discrete groups and $\mathcal{G}_v$ is amenable. From Lemma \ref{le42}, $\Lambda_v$ is surjective on each fiber. Thus, $\Lambda$ is bijective. In view of Lemma \ref{le41}, we also known that $\Lambda^{-1}$ is continuous. Thus $\Lambda$ is an isomorphism. Proposition \ref{pro41} shows that $\mathcal{G}\curvearrowright X$ and $\mathcal{H}\curvearrowright Y$ are conjugate.
\end{proof}

The following result is a generalization of \cite[Theorem 1.7]{LXG}.
\begin{corollary}\label{co41}
Let $\mathcal{G}$ and $\mathcal{H}$ be \'{e}tale group bundles such that each
fiber of $\mathcal{G}$ is amenable and torsion-free. Suppose that $\mathcal{G}\curvearrowright X$ is continuous $\mathcal{H}$-cocycle rigid. For an arbitrary groupoid action $\mathcal{H}\curvearrowright Y$, if
$\mathcal{G}\curvearrowright X$ and $\mathcal{H}\curvearrowright Y$ are isomorphic in the category $\mathrm{GS}$, then they are conjugate. In particular, if
$\mathcal{G}\curvearrowright X$ and $\mathcal{H}\curvearrowright Y$ are topologically free and continuously orbit equivalent, then they are conjugate.
\end{corollary}

For the general \'{e}tale groupoid case, we need the notion of ubiquitously fiberwise amenability in the sense of Ma-Wu (\cite{MW}). Given an \'{e}tale groupoid $\mathcal{H}$, for $A,K\subseteq \mathcal{H}$, define $$\partial_K^+A=KA\setminus A,\,\,\,\,\partial_K^-A=A\cap K^{-1}(\mathcal{H}\setminus A), \,\,\,\partial_KA=\partial_K^+A\cup \partial_K^-A.$$
For $K\subseteq \mathcal{H}$ and $\varepsilon>0$, an nonempty finite set $F\subseteq \mathcal{H}$ is called \emph{$(K,\varepsilon)$-F{\o}lner} if $|\partial_K F|\leq\varepsilon|F|$.

Recall that an \'{e}tale groupoid $\mathcal{H}$ is called \emph{ubiquitously fiberwise amenable} if, for any compact subset $K\subseteq \mathcal{H}$ and any $\varepsilon>0$, there exists a compact subset $L\subseteq \mathcal{H}$ such that for any unit $w\in \mathcal{H}^{(0)}$, there is a $(K,\varepsilon)$-F{\o}lner set contained in $Lw\cup \{w\}$ (\cite{MW}). In this situation,  for any nonempty compact subset $K\subseteq \mathcal{H}$, any $\varepsilon>0$ and any $w\in\mathcal{H}^{(0)}$, there is a nonempty finite set $F\subseteq \mathcal{H}_w$ such that $|KF\setminus F|\leq |\partial_KF|\leq\varepsilon|F|$.

 From \cite[Remark 5.6, Theorem 5.14 and Proposition 5.21]{MW}, each countable group $\Gamma$ is amenable if and only if it is ubiquitously fiberwise amenable as an \'{e}tale groupoid, which is also equivalent to that the transformation groupoid $\Gamma\rtimes X$ is ubiquitously fiberwise amenable for each minimal action $\Gamma$ on a second countable compact space $X$. Every almost finite and  ample \'{e}tale groupoid with compact unit space is ubiquitously fiberwise amenable. The following result is analogous to Lemma \ref{le42}.

\begin{proposition}\label{pro43}
Let $\mathcal{H}$ be a ubiquitously fiberwise amenable \'{e}tale groupoid and $\mathcal{L}$ be a wide subgroupoid of $\mathcal{H}$. If there exists a nonempty compact subset $K$ of $\mathcal{H}$ such that, for each $u\in \mathcal{H}^{(0)}$, there is a bijection $\alpha_u: \mathcal{L}_u\rightarrow \mathcal{H}_u$ such that $\alpha_u(\gamma)\in K\gamma$ for all $\gamma\in \mathcal{L}_u$. Then $\mathcal{L}=\mathcal{H}$.
\end{proposition}
\begin{proof} Suppose that, on the contrary, $\mathcal{L}\neq \mathcal{H}$. Choose $\gamma_0\in \mathcal{H}\setminus \mathcal{L}$, and let $u=s(\gamma_0)$, $r(\gamma_0)=v_0$. Since $\mathcal{L}$ is wide, we have $\mathcal{L}\gamma_0\neq \emptyset$ and $\mathcal{L}\gamma_0\cap \mathcal{L}=\emptyset$. From the hypothesis, there is a bijection $\alpha_u: \mathcal{L}_u\rightarrow \mathcal{H}_u$ such that $\alpha_u(\gamma)\in K\gamma$ for all $\gamma\in \mathcal{L}_u$. Then the map $\beta_u$, defined by $\beta_u(\sigma)=\alpha_u(\sigma\gamma_0^{-1})\gamma_0$ for $\sigma\in \mathcal{L}\gamma_0$, is a bijection from $\mathcal{L}\gamma_0$ onto $\mathcal{H}_u$. Clearly, $\beta_u(\sigma)\in K\sigma$ for each $\sigma\in \mathcal{L}\gamma_0$.

Since $\mathcal{H}$ is ubiquitously fiberwise amenable, for the compact set $K$ and $u\in \mathcal{H}^{(0)}$, there exists a nonempty finite subset $F\subseteq \mathcal{H}_u$ such that $|K^{-1}F\setminus F|\leq\frac 13|F|$. For $\gamma\in \alpha_u^{-1}(F)$, we have $\gamma\in \mathcal{L}_u$ and $\alpha_u(\gamma)\in F\cap K\gamma$, thus $\gamma\in \mathcal{L}_u\cap (K^{-1}F)$. Hence $\alpha_u^{-1}(F)\subseteq \mathcal{L}_u\cap (K^{-1}F)$. Note that $\alpha_u$ is bijective. We have
$$|F|=|\alpha_u^{-1}(F)|\leq |\mathcal{L}_u\cap (K^{-1}F)|\leq |\mathcal{L}_u\cap F|+|K^{-1}F\setminus F|\leq |\mathcal{L}_u\cap F|+\frac 13|F|.$$
Thus $|\mathcal{L}_u\cap F|\geq \frac 23 |F|$. By a similar way, we get that $\beta_u^{-1}(F)\subseteq \mathcal{L}\gamma_0\cap (K^{-1}F)$ and
$|\mathcal{L}\gamma_0\cap F|\geq \frac 23 |F|$. Since $\mathcal{L}_u\cap \mathcal{L}\gamma_0=\emptyset$, we have $$|F|\geq |\mathcal{L}_u\cap F|+|\mathcal{L}\gamma_0\cap F|\geq \frac 43 |F|,$$
which is a contradiction. Hence $\mathcal{L}=\mathcal{H}$.
\end{proof}

\begin{theorem}\label{th42}
Let $\mathcal{G}$ and  $\mathcal{H}$ be \'{e}tale groupoids such that $\mathcal{G}_v^v$ is torsion-free for each $v\in\mathcal{G}^{(0)}$ and $\mathcal{H}$ is ubiquitously fiberwise amenable. Given two actions $\mathcal{G}\curvearrowright X$ and $\mathcal{H}\curvearrowright Y$ on compact spaces, if there is an isomorphism $(\varphi,a)\in Hom(\mathcal{G}\curvearrowright X, \mathcal{H}\curvearrowright Y)$ such that the cocycle $a$ is continuously cohomologous to a strong groupoid homomorphism $\Lambda:\mathcal{G} \rightarrow \mathcal{H}$, then $\mathcal{G}\curvearrowright X$ and $\mathcal{H}\curvearrowright Y$ are conjugate.
\end{theorem}

\begin{proof}   Let $\mathcal{L}=\Lambda(\mathcal{G})$. From Lemma \ref{le41} and Proposition \ref{pro42}, $\mathcal{L}$ is an open wide subgroupoid and $\Lambda: \mathcal{G}\rightarrow \mathcal{H}$ is injective. Let $u: X\rightarrow \mathcal{H}$ be a continuous map for which the cocycle $a$ is continuously cohomologous to $\Lambda$. Then $K:=u(X)$ is compact in $\mathcal{H}$. We next show that $\Lambda$ is surjective.

For a given $w\in H^{(0)}$, since both of the restriction of $\Lambda$ to $\mathcal{G}^{(0)}$ and the anchor map $\rho_X$ are surjective, we can choose $v\in \mathcal{G}^{(0)}$ and $x\in X$ such that $w=\Lambda(v)$ and $v=\rho_X(x)$. Then  $\Lambda(\mathcal{G}_v)=\mathcal{L}_w$, thus the restriction $\Lambda_v:\gamma\in \mathcal{G}_v\mapsto \Lambda(\gamma)\in \mathcal{L}_w$ is bijective.

From Proposition \ref{pro32}, the map, $a_x: \gamma\in \mathcal{G}_v\mapsto a(\gamma,x)\in\mathcal{H}_{\rho_Y(\varphi(x))}$, is a bijection. By Definition \ref{def43} and its remark, we have $s(u(x))=w$ and $r(u(x))=\rho_Y(\varphi(x))$, thus the map, $\sigma\in \mathcal{H}_{\rho_Y(\varphi(x))}\mapsto \sigma u(x)\in \mathcal{H}_w$, is bijective, thus the map, $\gamma\in \mathcal{G}_v \mapsto a(\gamma,x)u(x)\in \mathcal{H}_w$, is bijective. Consequently, we have a bijection, $\alpha_w: \mathcal{L}_w\rightarrow \mathcal{H}_w$, defined by $a_w(\tau)=a(\Lambda_v^{-1}(\tau),x)u(x)$ for each $\tau\in \mathcal{L}_w$. By Definition \ref{def43},  $a(\gamma,x)u(x)=u(\gamma\cdot x)\Lambda_v(\gamma)$ for each $\gamma\in \mathcal{G}_v$. Thus $\alpha_w(\tau)\in K\tau$ for $\tau\in \mathcal{L}_w$. It follows from Proposition \ref{pro43} that $\mathcal{L}=\mathcal{H}$, thus $\Lambda$ is surjective. It follows from Lemma \ref{le41} and Proposition \ref{pro42} that $\Lambda$ is a groupoid isomorphism. Thus $\mathcal{G}\curvearrowright X$ and $\mathcal{H}\curvearrowright Y$ are conjugate from Proposition \ref{pro41}.
\end{proof}

The following corollaries are the direct results of Theorem \ref{th42} and Corollary \ref{co31}.
\begin{corollary}\label{co43}
Let $\mathcal{G}$ and  $\mathcal{H}$ be \'{e}tale groupoids such that $\mathcal{G}_v^v$ is torsion-free for each $v\in\mathcal{G}^{(0)}$ and $\mathcal{H}$ is ubiquitously fiberwise amenable. Assume that $\mathcal{G}\curvearrowright X$ is continuous $\mathcal{H}$-cocycle rigid.  For an arbitrary action $\mathcal{H}\curvearrowright Y$, if $\mathcal{G}\curvearrowright X$ and $\mathcal{H}\curvearrowright Y$ are isomorphic in $\mathrm{GS}$, then they are conjugate.  In particular, if $\mathcal{G}\curvearrowright X$ and $\mathcal{H}\curvearrowright Y$ are two topologically free and continuously orbit equivalent, then they are conjugate.
\end{corollary}

\begin{corollary}\label{co44} Let $G$ and $H$  be two countable groups such that $G$ is torsion-free and $H$ is amenable. Let $G\curvearrowright X$ and $H\curvearrowright Y$ be two topologically free and continuously orbit equivalent actions on compact spaces. If $G\curvearrowright X$ is continuously $H$-cocycle rigid, then these two actions are conjugate.
\end{corollary}

\begin{remark}\label{re44}  The above corollary is compared with Li's continuous orbit equivalence rigidity (\cite[Theorem 1.7]{LXG}), where the amenability of groups is assumed for $G$ rather than $H$. Under the remaining hypotheses these two amenability conditions are equivalent. Indeed, cocycle rigidity provides a homomorphism $\Lambda: G\rightarrow H$ cohomologous to the orbit-equivalence cocycle. Torsion-freeness implies that $\Lambda$ is injective, while compactness of $X$ and the bijectivity of the fiber map $a_x$ imply that $\Lambda(G)$ has finite index in $H$. Hence $G$ is amenable if and only if $H$ is amenable.

\end{remark}


\begin{thebibliography}{999}
\bibitem{TM} T. M. Carlsen, E. Ruiz, A. Sims and M. Tomforde, \emph{Reconstruction of groupoids and $C^*$-rigidity of dynamical systems}, Adv. Math., 390 (2021), 107923.

\bibitem{GC} G. de Castro and E. Kang, \emph{A categorical interpretation of continuous orbit equivalence for partial dynamical systems}, Bull. London Math. Soc., 57(12) (2025), 3637-3656.

\bibitem{FMM} F. Flores and M. M\u{a}ntoiu, \emph{Morphisms of groupoid actions and recurrence}, Topology Appl., 314 (2022), 108-122.

\bibitem{FMT} F. Flores and M. M\u{a}ntoiu, \emph{Topological dynamics of groupoid actions}, Groups Geom. Dyn., 16(3) (2022), 1005-1047.

\bibitem{Giordano1995} T. Giordano, I. F. Putnam and C. F. Skau,  \emph{Topological orbit equivalence and $C^*$-crossed products}, J. Reine Angew.  Math., 469 (1995), 51-111.

\bibitem{J} Y. L. Jiang, \emph{On continuous orbit equivalence rigidity for virtually cyclic group actions}, Groups Geom. Dyn., 17(2) (2023), 555-576.

\bibitem{LXG} X. Li, \emph{Continuous orbit equivalence rigidity}, Ergodic Theory Dynam. Systems, 38(4) (2018), 1543-1563.

\bibitem{LXP} X. Li, \emph{Partial transformation groupoids attached to graphs and semigroups}, Int. Math. Res. Not., 2017(17) (2017), 5233-5259.

\bibitem{MW} X. Ma and J. C. Wu, \emph{Fiberwise amenability of \'{e}tale groupoids}, preprint, 2026, arkiv: 2608.09796.

\bibitem{Q} X. Q. Qiang, \emph{Continuous orbit equivalence of groupoid actions}, AIMS Math., 11(5) (2026), 13287-13303.

\bibitem{QM} X. Q. Qiang and C. J. Hou, \emph{Continuous orbit equivalence of semigroup actions}, Acta Math. Sin. (Engl. Ser.), 40 (2024), 1581-1598.

\bibitem{QD} X. Q. Qiang and C. J. Hou, \emph{A note on the orbit equivalence of injective actions}, Filomat, 38 (2024), 9067-9079.

\bibitem{Renault1980} J. Renault, \emph{A groupoid approach to $C^*$-algebras},  Lecture Notes in Math, 793, Springer-Verlag, Berlin, 1980.

\bibitem{AS} A. Sims, G. Szab\'{o} and D. Willianms, \emph{Operator algebras and dynamics: groupoids, crossed products, and Rokhlin dimension}, Advanced Courses in Mathematics - CRM Barcelona, Birkh\"{a}user, Cham, 2020.

\bibitem{Tomiyama1996} J. Tomiyama,  \emph{Topological full groups and structure of normalizers in transformation group  $C^*$-algebras}, Pacific J.  Math., 173(2) (1996), 571-583.

\bibitem{DP} D. P. Williams, \emph{A tool kit for groupoid $C^*$-algebras},
Mathematical Surveys and Monographs, 241, American Mathematical Society, Providence, RI, 2019.
\end{thebibliography}
\end{document}